\documentclass[10pt,reqno]{amsart}

\usepackage[dvipsnames]{xcolor}
\usepackage{amsmath,amssymb,amsthm,amsfonts,enumerate,tikz,tikz-cd, bm}
\usepackage{mathrsfs,mathtools}
\usetikzlibrary{matrix,arrows,positioning,calc}
\usepackage[all]{xy}
\usepackage[bookmarksnumbered,colorlinks]{hyperref}
\usepackage{url}
\numberwithin{equation}{section}
\usepackage{graphicx}
\usepackage[T1]{fontenc}
\usepackage{textcomp}
\usepackage{palatino,helvet}

\usepackage{footmisc}
\usepackage{orcidlink}

\newtheorem{definition}{Definition}[section]
\newtheorem{remark}[definition]{Remark}
\newtheorem{example}[definition]{Example}
\newtheorem{theorem}[definition]{Theorem}
\newtheorem{proposition}[definition]{Proposition}
\newtheorem{lemma}[definition]{Lemma}
\newtheorem{corollary}[definition]{Corollary}

\theoremstyle{remark}

\usepackage{paralist}

\usepackage{latexsym,amssymb,amscd}
\usepackage{amsmath}
\usepackage[all]{xypic}
\usepackage{amsthm}

\DeclareMathOperator{\Ext}{Ext}
\DeclareMathOperator{\Hom}{Hom}
\DeclareMathOperator{\Tor}{Tor}

\DeclareMathOperator{\Ker}{Ker}
\DeclareMathOperator{\Ch}{Ch}

\newcommand{\class}[1]{\mathcal{#1}}   

\newcommand{\A}{\mathsf{A}}
\newcommand{\B}{\mathsf{B}}
\newcommand{\C}{\mathsf{C}}
\newcommand{\D}{\mathsf{D}}
\newcommand{\X}{\mathsf{X}}

\newcommand{\set}{\mathsf{S}}
\newcommand{\U}{\mathsf{U}}
\newcommand{\V}{\mathsf{V}}

\newcommand{\rac}{{}_R\mathsf{AC}}

\newcommand{\lvr}{\mathsf{L}_R}

\newcommand{\fp}{\mathsf{FP}}
\newcommand{\lacdim}{\mathsf{l.gl.ad}}
\newcommand{\racdim}{\mathsf{r.gl.ad}}
\newcommand{\lldim}{\mathsf{l.gl.ld}}
\newcommand{\rldim}{\mathsf{r.gl.ld}}

\newcommand{\chf}{\textnormal{Ch}^b(\fp_\infty)}
\newcommand{\dchf}{\class{D}^b(\fp_\infty)}
\newcommand{\sgf}{\mathcal{D}^{sg}_{\infty}(R)}

\newcommand{\rmod}{{}_R\mathsf{Mod}}
\newcommand{\modr}{\mathsf{Mod}_R}

\newcommand{\resdim}{\mathrm{resdim}}
\newcommand{\coresdim}{\mathrm{coresdim}}

\begin{document}
\title[FP${}_\infty$-regular rings]{FP${}_\infty$-regular rings, chain complex conditions and singularity categories}
\author{Sergio Estrada\orcidlink{0000-0001-8209-0860}}
\address[S. Estrada]{Departamento de Matem\'aticas. Facultad de Matem\'aticas. Universidad de Murcia. Campus Espinardo. 30100. Murcia, ESPA\~NA}
\email{sestrada@um.es}
\urladdr{https://portalinvestigacion.um.es/investigadores/332003/detalle}

\author{James Gillespie\orcidlink{0009-0008-2592-947X}}
\address[J. Gillespie]{Ramapo College of New Jersey \\
         School of Theoretical and Applied Science \\
         505 Ramapo Valley Road \\
         Mahwah, NJ 07430\\ U.S.A.}
\email{jgillesp@ramapo.edu}
\urladdr{http://pages.ramapo.edu/~jgillesp/}

\author{Marco A. P\'erez\orcidlink{0000-0002-8244-6983}}
\address[M. A. P\'erez]{Instituto de Matem\'atica y Estad\'istica ``Prof. Ing. Rafael Laguardia''. Facultad de Ingenier\'ia. Universidad de la Rep\'ublica. CP11300. Montevideo, URUGUAY}
\email{mperez@fing.edu.uy}
\urladdr{https://sites.google.com/view/maperez/}


\begin{abstract}
We study a generalization of the concept of regularity for arbitrary rings, which recovers the already known notions of regularity for Noetherian and coherent rings. Namely, a ring is left $\text{FP}_\infty$-regular if every left module of type $\text{FP}_\infty$ has finite projective dimension. These rings are characterized in terms of certain properties of (exact) chain complexes of absolutely clean (or level) modules. Moreover, from the class of modules of type $\text{FP}_\infty$, we propose a generalization of singularity categories that complements our interpretation of $\text{FP}_\infty$-regular rings. Specifically, a ring is left $\text{FP}_\infty$-regular if and only if its associated singularity category is trivial. Some classical results from the literature about regularity of Noetherian and coherent rings are recovered.
\end{abstract}
\maketitle


\setcounter{tocdepth}{1}
\tableofcontents


\section{Introduction}\label{sec:intro}

The classical notion of regularity goes back to Krull's work on regular local rings \cite{Kru38}. A commutative Noetherian local ring $(R,\mathfrak m,k)$ is regular if $\dim R=\dim_k(\mathfrak m/\mathfrak m^2)$, that is, if its Krull dimension equals the dimension of its cotangent space over the residue field $k$. The Auslander--Buchsbaum--Serre criterion gives a homological characterization of regularity: such a ring is regular if and only if it has finite global dimension \cite{AB57,Ser56}. More generally, a commutative Noetherian ring $R$ is regular if $R_{\mathfrak p}$ is regular for every prime ideal $\mathfrak p$ \cite{AB56}. Equivalently, every finitely generated $R$-module has finite projective dimension \cite[Lem. 4.5]{BassMurthy67}, and it suffices to only test this for the ideals of $R$. These projective dimensions need not have a \emph{uniform} finite bound, so a regular Noetherian ring may have infinite global dimension. The homological characterization allows for the extension to non-commutative rings:  Bass, Heller, and Swan called a left Noetherian
ring \emph{left regular} if every finitely generated left module has finite projective dimension \cite[\S1]{BassHellerSwan64}. Again, it suffices here to check the left ideals.

Bertin extended the notion of regular rings to local and coherent commutative rings in his work \cite{bertin-coherent-regular,Ber72}. Specifically, he called such rings  \emph{regular} if every finitely generated ideal has finite projective dimension. Following this, there is a rather nuanced history of coherent regular rings involving several authors, and ultimately Glaz in \cite{glaz} applied Bertin's same definition to an arbitrary commutative ring.  Gillespie and Iacob \cite[Def. 2.1]{GillespieIacob} used this definition in the non-commutative setting, calling a ring \emph{left regular} if every finitely generated left ideal has finite projective dimension. Under left coherence, this is equivalent to requiring that every finitely presented left $R$-module has finite projective dimension \cite[Prop. 2.2]{GillespieIacob}.

Regular rings can also be described in terms of properties of their unbounded chain complexes. Indeed, Iacob and Iyengar \cite{IacobIyengar} obtained characterizations of Noetherian regular rings involving complexes of injective, projective, and flat modules. In particular, a left Noetherian ring $R$ was shown to be left regular if, and only if, every exact complex of injective left $R$-modules is contractible. Recently, Gillespie and Iacob \cite{GillespieIacob} extended these characterizations to coherent rings and added further characterizations in terms of complexes of FP-injective modules. Christensen, Estrada, and Thompson \cite{lars-sergio-peder} used different methods to obtain these and other characterizations. They also proved that several of these chain-complex conditions remain equivalent over arbitrary rings.

The purpose of this paper is to obtain characterizations analogous to those of Iacob and Iyengar but for a general associative ring $R$ with identity. The role of modules of type $\text{FP}_\infty$ will be key to obtaining our characterizations. These are defined as the left $R$-modules admitting a projective resolution whose terms are finitely generated. We shall say that $R$ is \emph{left $\text{FP}_\infty$-regular} if every left $R$-module of type $\text{FP}_\infty$ has finite projective dimension. Over a left coherent ring, it is well-known that the left $R$-modules of type $\text{FP}_\infty$ coincide with the finitely presented modules, so this condition recovers regularity for such rings. Similarly, over a left Noetherian ring, it recovers the corresponding condition on finitely generated modules. 

Our notion of left $\text{FP}_\infty$-regularity has already appeared in the literature. It is simply called \emph{left regularity} in \cite[Def. 4.1]{Par25}, where it is studied in connection with finiteness conditions and algebraic $K$-theory. We prefer the term ``$\text{FP}_\infty$-regular'' to point out the importance of modules of type $\text{FP}_\infty$ and to distinguish our concept from the Bertin--Glaz definition  in the case that coherence is not assumed.


\subsection*{Organization and main results}

Section \ref{sec:prelims} discusses some preliminary concepts from relative homological algebra. Since they are central to this paper, we recall  the absolutely clean and level modules of \cite{bravo-gillespie-hovey}. One may think of these modules as playing the role of the injective and flat modules over a general ring, but with the distinction that they are defined relative to the class of all modules of type $\text{FP}_\infty$.

In Section \ref{sec-dimensions} we define the \emph{left global absolutely clean dimension}  and the \emph{right global level dimension} of an arbitrary ring $R$. Our main result here is that these dimensions coincide and are equal to the supremum of the projective dimensions of all left $R$-modules of type $\mathsf{FP}_\infty$ (Theorem \ref{theorem-global-abs-lev-dim}). This extends a classical result of Stenstr\"om \cite[Thm. 3.3]{stenstrom-fp} which says that the weak global dimension and the left global FP-injective dimension of a left coherent ring coincide with the supremum of the projective dimensions of finitely presented left modules. We give a number of related facts and interesting  examples. For one, Corollary \ref{cor-weak-global-FP-dim} and Example \ref{example-inequal}  show that the common value  of our new dimensions, $\lacdim(R) = \rldim(R)$, can be strictly smaller than the weak global dimension of $R$.

In  Section \ref{sec:FPinfty-regular} we define left $\mathsf{FP}_\infty$-regular rings and establish our chain-complex characterizations of those rings.  The main result is Theorem \ref{theo:FPinfty-regular-characterization}. It shows that $R$ is left $\mathsf{FP}_\infty$-regular if, and only if, every acyclic complex of absolutely clean left $R$-modules has absolutely clean cycles, or equivalently, every acyclic complex of level right $R$-modules has level cycles. The theorem contains another characterization in terms of chain complexes of injectives. We also give a short proof of faithfully flat descent of $\mathsf{FP}_\infty$-regularity along central algebra extensions of
commutative rings (Proposition \ref{prop:Grothendieck}) generalizing a classical result of Grothendieck \cite[Prop. 17.3.3(i)]{grothendieck} and two recent results of Shaul \cite[Corolls. 2.15 and 2.16]{shaul} (Remark \ref{rmk:Grothendieck}) .

Section \ref{sec:nvonNeumann}  is a study of a stronger form of regularity, which we call \emph{left $n$-von Neumann} regularity, that requires every left $R$-module of type $\mathsf{FP}_n$ be projective. We characterize these rings as those left $n$-coherent rings with $\lacdim(R) = 0$ (see Proposition \ref{prop-left-n-von-Neuman-reg}). This includes both the classical von Neumann regular case, when $n = 1$, and the case $n = \infty$. Further  characterizations are given in Corollary \ref{coro:nreg-and-purity} in terms of $\text{FP}_n$-purity.

Finally, in Section \ref{sec-singularity} we extend the classical singularity category to what we call the $\mathsf{FP}_\infty$-singularity category of a general ring $R$. It is the Verdier quotient of the bounded derived category of modules of type $\mathsf{FP}_\infty$, by the thick subcategory of perfect complexes. We show in Theorem~\ref{prop-characterize-fp} that it detects $\mathsf{FP}_\infty$-regularity in the sense that $R$ is left $\mathsf{FP}_\infty$-regular if, and only if,  this singularity category vanishes.


\section{Preliminaries}\label{sec:prelims}


\subsection*{Notations}

Throughout, $\rmod$ and $\modr$ denote the categories of (unital) left and right $R$-modules and homomorphisms between them, respectively, where $R$ is an associative ring with identity $1_R \neq 0_R$. The corresponding categories of chain complexes of left and right $R$-modules are denoted by $\Ch(\rmod)$ and $\Ch(\modr)$. Most of the definitions and properties below are stated in $\rmod$, but have their corresponding analogs in $\modr$, $\Ch(\rmod)$ and $\Ch(\modr)$.


\subsection*{Relative homological dimensions}

Given a left $R$-module $M$ and $\X \subseteq \rmod$, the \emph{$\X$-resolution dimension} of $M$, denoted $\resdim_{\X}(M) = d$, is defined as the smallest non-negative integer $d$, if it exists, such that there exists an exact sequence
\[
0 \to X_d \to X_{d-1} \to \cdots \to X_1 \to X_0 \to M \to 0
\]
with $X_k \in \X$ for every $0 \leq k \leq d$. Otherwise, we set $\resdim_{\X}(M) = \infty$. The \emph{$\X$-coresolution dimension} of $M$ is defined dually, and will be denoted by $\coresdim_{\X}(M)$.


\subsection*{Cotorsion pairs}

Two classes $\A$ and $\B$ of left $R$-modules form a \emph{cotorsion pair} $(\A,\B)$ if
\begin{align*}
\A & = {}^{\perp_1}\B := \{ M \in \rmod \ \text{:} \ \Ext^1_R(M,B) = 0 \text{ for every } B \in \B \}, \\
\B & = \A^{\perp_1} := \{ M \in \rmod \ \text{:} \ \Ext^1_R(A,M) = 0 \text{ for every } A \in \A \}.
\end{align*}
Moreover, if $\Ext^i_R(A,B) = 0$ for every $A \in \A$, $B \in \B$ and positive integer $i > 0$, then the cotorsion pair $(\A,\B)$ is said to be \emph{hereditary}.

A cotorsion pair $(\A,\B)$ is \emph{cogenerated} by a class $\set \subseteq \rmod$ if $\B = \set^{\perp_1}$. If $\set$ is a set, then Eklof and Trlifaj's \cite[Thm. 10]{ET01} asserts that $(\A,\B)$ is \emph{complete}, which means that for every $M \in \rmod$ there are short exact sequences $B \rightarrowtail A \twoheadrightarrow M$ and $M \rightarrowtail B' \twoheadrightarrow A'$ with $A, A' \in \A$ and $B, B' \in \B$.

Regarding cotorsion pairs and relative homological dimensions, one can note the following result, whose proof is left to the reader.

\begin{proposition}\label{prop:stable_dim}
Let $(\A,\B)$ be a hereditary cotorsion pair in $\rmod$ cogenerated by a class $\set$. Then, the following assertions are equivalent for any non-negative integer $d \geq 0$ and any $M \in \rmod$:
\begin{enumerate}[(a)]
\item $\coresdim_{\B}(M) \leq d$.

\item $\Ext^{d+1}_R(S,M) = 0$ for all $S \in \set$.

\item $\Ext^{d+i}_R(S,M) = 0$ for all $S \in \set$ and $i > 0$.

\item Whenever $0 \to M \to B^0 \to B^1 \to \cdots \to B^{d-1} \to M^d \to 0$ is exact with each $B^{k} \in \B$, then $M^d \in \B$.
\end{enumerate}
\end{proposition}

\begin{remark}\label{rmk:stable1}
Let $(\A,\B)$ be a cotorsion pair in $\rmod$ cogenerated by a class $\set$. We say that $\coresdim_{\B}(-)$ is \textbf{stable} (with respect to $\set$) if the equivalence between (a), (b), (c) and (d) in the previous proposition holds for every $M \in \rmod$ and $d \geq 0$. Note that if $\coresdim_{\B}(-)$ is stable, then $(\A,\B)$ is hereditary. Indeed, one can show that $\B$ is closed under cokernels of monomorphisms using the equivalence between (b) and (c) in the previous proposition for $d = 0$.
\end{remark}


\subsection*{Tor--pairs}

Given classes of modules $\U \subseteq \modr$ and  $\V \subseteq \rmod$, we say that $(\U,\V)$ forms a \emph{Tor--pair} (see \cite[p. 121]{trlifaj-book-vol1}) if
\begin{align*}
\U & = {}^{\top_1}\V := \{ N \in \modr \ \text{:} \ \Tor^R_1(N,V) = 0 \text{ for every } V \in \V \}, \\
\V & = \U{}^{\top_1} := \{ M \in \rmod  \ \text{:} \ \Tor^R_1(U, M) = 0 \text{ for every } U \in \U \}.
\end{align*}
We will say that a Tor--pair $(\U,\V)$ is \emph{generated} by a class $\set \subseteq \rmod$ if $\U = {}^{\top_1}\set$. Similarly, $(\U,\V)$ is \emph{generated} by a class $\mathsf{T} \subseteq \modr$ if $\V = \mathsf{T}^{\top_1}$. Note that any class $\set \subseteq \rmod$ generates a Tor--pair, $({}^{\top_1}\set,  ({}^{\top_1}\set)^{\top_1})$.

\begin{lemma}\label{lemma-Tor-hered}
The following conditions are equivalent for a Tor--pair $(\U,\V)$:
\begin{enumerate}[(a)]
\item $\V$ is closed under taking kernels of epimorphisms, or just projective syzygies.
\item $\U$ is closed under taking kernels of epimorphisms, or just projective syzygies.
\item $\Tor^R_i(U,V) = 0$ for all $U\in\U$, $V\in\V$, and $i>0$.
\end{enumerate}
Moreover, if $(\U,\V)$ is generated by $\set \subseteq \rmod$, then these  are equivalent to:
\begin{enumerate}[(d)]
\item $\U =  {}^{\top}\set := \{ N \in \modr \ \text{:} \ \Tor^R_i(N,S) = 0 \text{ for every } S \in \set \text{ and every } i \geq 1 \}$.
\end{enumerate}
\end{lemma}

\begin{proof}
The proof that these conditions are equivalent is similar to the proof of the analogous hereditary conditions for cotorsion pairs; see \cite[Lem.~1.2.8 \& Thm.~1.2.10]{juanramon}. We will just prove (b) and (d) are equivalent because  all of the other arguments are similar.
\begin{itemize}
\item (b) $\Rightarrow$ (d): By definitions, we have ${}^{\top}\set \subseteq {}^{\top_1}\set = \U$.  Conversely, let $N \in \U$ be arbitrary. Write a short exact sequence $0 \xrightarrow{} K \xrightarrow{} P \xrightarrow{} N \xrightarrow{} 0$ with $P$ a projective right $R$-module. By condition (b) we get that  $K\in\U= {}^{\top_1}\set$. So for any $S\in\set$,  the exact sequence $\Tor^R_2(P,S) \xrightarrow{}\Tor^R_2(N,S) \xrightarrow{}\Tor^R_1(K,S)$ has both ends equal to 0. Hence $\Tor^R_2(N,S) =0$. Since $N\in \U$ was taken  arbitrarily, and since  $K\in\U$, we may conclude that $\Tor^R_2(K,S) =0$ too. Then by induction we obtain that  $\Tor^R_i(N,S) =0$ for all $i>0$.
\item (d) $\Rightarrow$ (b): Let $0 \xrightarrow{} K \xrightarrow{} U_1 \xrightarrow{} U_0 \xrightarrow{} 0$ be a short exact sequence of right $R$-modules with $U_1, U_0 \in \U$. Then  $\Tor^R_2(U_0,S) \xrightarrow{}\Tor^R_1(K,S) \xrightarrow{}\Tor^R_1(U_1,S)$ is exact for any $S\in\set$ and both ends are 0 by hypothesis. So, $K\in  {}^{\top_1}\set=\U$.
\end{itemize}
\end{proof}

A Tor--pair $(\U,\V)$ is \emph{hereditary} if it satisfies any of the equivalent conditions of Lemma~\ref{lemma-Tor-hered}.

Now we have the following analog to Proposition \ref{prop:stable_dim}, but based on  $\Tor^R_1(-,\sim)$.

\begin{proposition}\label{prop:stable_dim2}
Let $(\U,\V)$ be a hereditary Tor--pair generated by a class $\set \subseteq \rmod$. Then, the following assertions are equivalent for any non-negative integer $d \geq 0$ and any $N \in \modr$:
\begin{enumerate}[(a)]
\item $\resdim_{\U}(N) \leq d$.

\item $\Tor^R_{d+1}(N,S) = 0$ for all $S \in \set$.

\item $\Tor^R_{d+i}(N,S) = 0$ for all $S \in \set$ and $i > 0$.

\item Whenever $0 \to N_d \to U_{d-1} \to \cdots \to U_1 \to U_0 \to N \to 0$ is exact with each $U_k \in \U$, then $N_d \in \U$. \\
\end{enumerate}
\end{proposition}

\begin{proof} ~\
\begin{itemize}
\item (d) $\Rightarrow$ (a): Consider a partial projective resolution of $N$, say
\[
0 \to N_d \to P_{d-1} \to \cdots \to P_1 \to P_0 \to N \to 0
\]
where $P_k$ is projective for every $0 \leq k \leq d-1$. Note that $P_k \in {}^{\top_1}\V = \U$. Thus, by (d) we have that $N_d \in \U$, and hence $\resdim_{\U}(N) \leq d$.
\item (a) $\Rightarrow$ (c): Suppose $\resdim_{\U}(N) \leq d$. Then, there exists an exact sequence
\[
0 \to U_d \to U_{d-1} \to \cdots \to U_1 \to U_0 \to N \to 0
\]
with $U_k \in \U$ for every $0 \leq k \leq d$. Since $\Tor^R_{j}(U,S) = 0$ for every $U \in \U$, $S \in\set$ and $j \geq 1$, we have that $\Tor^R_{d+i}(N,S) \cong \Tor^R_{i}(U_d,S) = 0$.

\item (c) $\Rightarrow$ (b): Immediate.

\item (b) $\Rightarrow$ (d):  Suppose we are given an exact sequence
\[
0 \to N_d \to U_{d-1} \to \cdots \to U_1 \to U_0 \to N \to 0
\]
with $U_k \in \U$ for every $0 \leq k \leq d-1$. Since $\Tor^R_{j}(U,S) = 0$ for every $U \in \U$, $S\in\set$ and $j \geq 1$, we have that $\Tor^R_{1}(N_d,S) \cong \Tor^R_{d+1}(N,S) = 0$ for every $S \in \set$. In other words, $N_d \in {}^{\top_1}\set = \U$.
\end{itemize}
\end{proof}

\begin{remark}\label{rmk:stable2}
Following Remark \ref{rmk:stable1}, if $(\U,\V)$ is a Tor--pair \emph{generated} by a class $\set \subseteq \rmod$, we say that $\resdim_{\U}(-)$ is \textbf{stable} (with respect to $\set$) if the equivalence between (a), (b), (c) and (d) holds for every $N \in \modr$ and $d \geq 0$. Note that if $\resdim_{\U}(-)$ is stable, then the equivalence of (b) and (c) for the case $d=0$ implies that  $\U = {}^{\top}\set$ and therefore $(\U,\V)$ is hereditary by  Lemma \ref{lemma-Tor-hered} (d).
\end{remark}


\subsection*{Approximations}

Given a class $\X$ of left $R$-modules, a homomorphism $\varphi \colon X \to M$ with $X \in \X$ is an \emph{$\X$-precover} of a left $R$-module $M$ if for every $\varphi' \colon X' \to M$ with $X' \in \X$ there exists $h \colon X' \to X$ such that $\varphi' = \varphi \circ h$. An $\X$-precover $\varphi \colon X \to M$ is an \emph{$\X$-cover} if for the case $X' = X$ and $\varphi' = \varphi$, the equality $\varphi = \varphi \circ h$ can only be completed by automorphisms $h$ of $X$. Finally, an $\X$-precover $\varphi \colon X \to M$ is \emph{special} if $\varphi$ is epic and ${\rm Ker}(\varphi) \in \X^{\perp_1}$. The concepts of (\emph{special}) (\emph{pre})\emph{envelopes} are dual.


\subsection*{Duality pairs}

Introduced by Holm and J{\o}rgensen in \cite{HJ09}, two classes $\C \subseteq \modr$ and $\D \subseteq \rmod$ form a \emph{duality pair} $(\C,\D)$ if:
\begin{enumerate}[(1)]
\item $C \in \C$ if, and only if, $C^+ := \Hom_{\mathbb{Z}}(C,\mathbb{Q / Z}) \in \D$.

\item $\D$ is closed under direct summands and finite coproducts.
\end{enumerate}
One has a similar notion of duality pair in the case $\C$ is a class of left   $R$-modules, and $\D$ a class of right $R$-modules.

A duality pair $(\C,\D)$ is called:
\begin{itemize}
\item \emph{symmetric} if $(\D, \C)$ is also a duality pair;

\item \emph{(co)product-closed} if $\C$ is closed under (co)products;

\item \emph{perfect} if it is coproduct closed, $\C$ is closed under extensions and $R \in \C$ as a right $R$-module;

\item \emph{complete} if it is perfect and symmetric.
\end{itemize}
The previous types of duality pairs are important since they induce approximations by the classes $\C$ and $\D$. Indeed, it was proven in \cite[Thm. 3.1]{HJ09} that:
\begin{itemize}
\item If $(\C,\D)$ is coproduct closed, then $\C$ is covering.

\item If $(\C,\D)$ is product closed, then $\C$ is preenveloping.

\item If $(\C,\D)$ is perfect, then $(\C,\C^{\perp_1})$ is a \emph{perfect} cotorsion pair in $\modr$ (that is, a cotorsion pair such that $\C$ is covering and $\C^{\perp_1}$ is enveloping).
\end{itemize}


\subsection*{Modules of finite type and their orthogonal complements}

Given a non-negative integer $n \geq 0$, we say that a left $R$-module $F$ is \emph{of type $\textrm{FP}_n$} if there exists an exact sequence
\[
P_n \to P_{n-1} \to \cdots \to P_1 \to P_0 \to F \to 0
\]
where each $P_k$ is finitely generated and free. Let us denote the class of modules of type $\textrm{FP}_n$ by $\fp_n$. The class of \emph{modules of type $\textrm{FP}_\infty$}, on the other hand, is defined as the intersection $\fp_\infty := \bigcap_{n \geq 0} \fp_n$, or equivalently, $F \in \fp_\infty$ if there exists an exact complex
\[
\cdots \to P_n \to P_{n-1} \to \cdots \to P_1 \to P_0 \to F \to 0
\]
where $P_n$ is finitely generated and free for every $n \geq 0$.

The classes $\fp_n$ and $\fp_\infty$ are skeletally small, and so they cogenerate complete cotorsion pairs $({}^{\perp_1}(\fp_n^{\perp_1}),\fp_n^{\perp_1})$ and $({}^{\perp_1}(\fp_\infty^{\perp_1}),\fp_\infty^{\perp_1})$. The latter is always hereditary by \cite[Prop. 2.7]{bravo-gillespie-hovey}. As for the other cotorsion pairs, the case $n=0$ is also always hereditary, but for $n\geq 1$ it is hereditary if, and only if, $R$ is \emph{left $n$-coherent}, that is, $\fp_n \subseteq \fp_{n+1}$ (see \cite[Thm. 5.5]{bravo-perez}).
Moreover, it is known that $({}^{\top_1}\fp_\infty,\fp_\infty^{\perp_1})$ and $({}^{\top_1}\fp_n,\fp_n^{\perp_1})$ are complete duality pairs, with ${}^{\top_1}\fp_\infty$, $\fp_\infty^{\perp_1}$, ${}^{\top_1}\fp_n$ and $\fp_n^{\perp_1}$ closed under products and coproducts for every $n > 1$ (see \cite[Props. 2.7, 2.10 \& Thm. 2.12]{bravo-gillespie-hovey} and \cite[Props. 3.5, 3.6, 3.10 \& 3.11]{bravo-perez}). In particular, $({}^{\top_1}\fp_\infty,[{}^{\top_1}\fp_\infty]^{\perp_1})$ and $({}^{\top_1}\fp_n,[{}^{\top_1}\fp_n]^{\perp_1})$ are perfect cotorsion pairs, and the classes ${}^{\top_1}\fp_\infty$, $\fp_\infty^{\perp_1}$, ${}^{\top_1}\fp_n$ and $\fp_n^{\perp_1}$ are preenveloping for $n > 1$.

The classes $\fp_n$ also generate Tor--pairs for each $0 \leq n \leq \infty$. These turn out to be precisely $({}^{\top_1}\fp_n, \varinjlim \fp_n)$, where $\varinjlim \fp_n$ denotes the \emph{direct limit closure} of $\fp_n$. That is, $\varinjlim \fp_n$ is the class of all left $R$-modules equaling the colimit of some directed system of modules in $\fp_n$. Note that for the cases $n=0$ and $n=1$ the Tor--pair we obtain is nothing more than the one consisting of all flat right $R$-modules along with \emph{all} left $R$-modules. The fact that the Tor--pair generated by $\fp_n$ is exactly  $({}^{\top_1}\fp_n, \varinjlim \fp_n)$ whenever $n>1$ follows from \cite[Thm. 8.40]{trlifaj-book-vol1} (but note that there they are working with classes of  \emph{right} $R$-modules of type $\textrm{FP}_n$ while we are using the \emph{left} module version). The case $n=\infty$ yields a hereditary Tor--pair for any ring $R$, by  Lemma \ref{lemma-Tor-hered} along with \cite[Prop. 2.10]{bravo-gillespie-hovey}. For all other $n>1$, the Tor--pair is hereditary if, and only if, $R$ is left $n$-coherent;  by  Lemma \ref{lemma-Tor-hered} along with \cite[Thm. 5.6]{bravo-perez}.

From now on, we use the notations
\begin{align*}
\rac & \coloneqq \fp_\infty^{\perp_1} & & \text{and} & \lvr & \coloneqq {}^{\top_1}\fp_\infty.
\end{align*}
Left (resp. right) $R$-modules in $\rac$ (resp. $\lvr$) are called \emph{absolutely clean} (resp. \emph{level}). Modules in $\fp_n^{\perp_1}$ and ${}^{\top_1}\fp_n$, on the other hand, are called \emph{$\text{FP}_n$-injective} and \emph{$\text{FP}_n$-flat} (see \cite[Defs. 3.1 \& 3.2]{bravo-perez}). If $n = 0$, then $\fp_0^{\perp_1}$ and ${}^{\top_1}\fp_0$ are the classes of injective left $R$-modules and flat right $R$-modules, which we denote by ${}_R\mathsf{I}$ and $\mathsf{F}_R$. One also obtains $\mathsf{F}_R = {}^{\top_1}\fp_1$.


\subsection*{Special complexes}

We recall the following concepts from \cite{gillespie,gillespie-degreewise-model-strucs}. Let
\[
X_\bullet = \cdots \to X_{m+1} \xrightarrow{\partial_{m+1}} X_m \xrightarrow{\partial_m} X_{m-1} \to \cdots
\]
be a chain complex in $\Ch(\rmod)$ and $(\A,\B)$ be a cotorsion pair in $\rmod$. We say that $X_\bullet$ is an \emph{$\A$-complex} if $X_\bullet$ is exact and $Z_m(X) := \Ker(\partial_m) \in \A$ for all $m \in \mathbb{Z}$. On the other hand, $\B$-complexes are defined in the same way. We let $\widetilde{\A}$ and $\widetilde{\B}$ denote the classes of $\A$-complexes and $\B$-complexes.

The complex $X_\bullet$ is a \emph{dw $\A$-complex} if $X_m \in \A$ for all $m \in \mathbb{Z}$. We let ${\rm dw}\,\widetilde{\A}$ denote the class of dw $\A$-complexes. By ${\rm ex}\,\widetilde{\A}$ we denote the class of complexes in ${\rm dw}\,\widetilde{\A}$ which are also exact. The classes ${\rm dw}\,\widetilde{\B}$ and ${\rm ex}\,\widetilde{\B}$ are defined similarly.

Finally, $X_\bullet$ is a \emph{dg $\A$-complex} if $X_\bullet \in {\rm dw}\,\widetilde{\A}$ and every chain map $X_\bullet \to B_\bullet$ is null-homotopic whenever $B_\bullet \in \widetilde{\B}$. Dg $\B$-complexes are defined dually. We let ${\rm dg}\,\widetilde{\A}$ and ${\rm dg}\,\widetilde{\B}$ denote the classes of dg $\A$-complexes and dg $\B$-complexes.

In what follows, the reader can find a proof for the following properties in \cite[Prop. 3.6 \& Thm. 3.12]{gillespie}.

\begin{proposition}\label{prop:dg-complexes}
If $(\A,\B)$ is a hereditary complete cotorsion pair in $\rmod$, then $(\widetilde{\A},{\rm dg}\,\widetilde{\B})$ and $({\rm dg}\,\widetilde{\A},\widetilde{\B})$ are cotorsion pairs in $\Ch(\rmod)$, and $\widetilde{\A}$ (resp., $\widetilde{\B}$) coincides with the class of exact complexes in ${\rm dg}\,\widetilde{\A}$ (resp., in ${\rm dg}\,\widetilde{\B}$).
\end{proposition}


\section{Absolutely clean and level dimensions}\label{sec-dimensions}

For a general ring $R$, we define its global level and absolutely clean dimensions. We prove an equality relating them to the usual projective and flat dimensions of $R$-modules of type $\textrm{FP}_{\infty}$.


\subsection*{Absolutely clean and level dimensions}

Recall that we are letting $\rac$ denote the class of all absolutely clean left $R$-modules and $\lvr$ denote the class of all level right $R$-modules.  The dimensions defined below appeared first in \cite[Def. 3.1]{gillespie-AC-Gorenstein-stable}.

\begin{definition}
For $M \in \rmod$ and $N \in \modr$, the \textbf{absolutely clean} dimension of $M$ and the \textbf{level} dimension of $N$ are defined by
\begin{align*}
\mathsf{ad}(M) & := \coresdim_{\rac}(M) & & \text{and} & \mathsf{ld}(N) & := \resdim_{\lvr}(N).
\end{align*}
\end{definition}
These dimensions are refinements of the injective and flat dimensions in the following sense. Since injective modules are absolutely clean, we have $\mathsf{ad}(M) \leq \mathsf{id}(M)$ for every $M \in \rmod$, and since flat modules are level we also have $\mathsf{ld}(N) \leq \mathsf{fd}(N)$ for every $N \in \modr$.

It was shown in \cite[\S\,2]{bravo-gillespie-hovey} that
\begin{align*}
\Ext^i_R(F,A) & = 0 & & \text{and} & \Tor^R_i(L,F) & = 0
\end{align*}
for all $i > 0$, whenever $F \in \fp_\infty$, $A \in \rac$ and $L \in \lvr$. So by Propositions \ref{prop:stable_dim} and \ref{prop:stable_dim2},  we obtain the following lemmas, which also can be found in \cite[Lems. 3.2 \& 3.3]{gillespie-AC-Gorenstein-stable} or \cite[Thms. 2.12 \& 2.22]{zhu}.

\begin{lemma}[absolutely clean dimension Lemma]\label{lemma-abs clean dimension lemma}
The following are equivalent for every $M \in \rmod$ and $d \geq 0$:
\begin{enumerate}[(a)]
\item $\mathsf{ad}(M) \leq d$
\item $\Ext_R^{d+1}(F,M) = 0$ for all $F \in \fp_{\infty}$.
\item $\Ext_R^{d+i}(F,M) = 0$ for all $i \geq 1$ and all $F \in \fp_{\infty}$.
\item Whenever $0 \xrightarrow{}  M \xrightarrow{} A^0 \xrightarrow{} A^1 \xrightarrow{} \cdots \xrightarrow{} A^{d-1} \xrightarrow{} M^d \xrightarrow{} 0$ is exact with each $A^i \in \rac$, then $M^d \in \rac$.
\end{enumerate}
\end{lemma}

\begin{lemma}[level dimension Lemma]\label{lemma-level dimension lemma}
The following are equivalent for every $N \in \modr$ and $d \geq 0$:
\begin{enumerate}[(a)]
\item $\mathsf{ld}(N) \leq d$
\item $\Tor^R_{d+1}(N,F) = 0$ for all $F \in \fp_{\infty}$.
\item $\Tor^R_{d+i}(N,F) = 0$ for all $i \geq 1$ and all $F \in \fp_{\infty}$.
\item Whenever $0 \xrightarrow{}  N_d \xrightarrow{} L_{d-1} \xrightarrow{} \cdots \xrightarrow{} L_1 \xrightarrow{} L_0 \xrightarrow{} N \xrightarrow{} 0$ is exact with each $L_i \in \lvr$, then $N_d \in \lvr$.
\end{enumerate}
\end{lemma}

\begin{remark}
If one defines the \textbf{$\bm{\text{FP}_n}$-injective} and \textbf{$\bm{\text{FP}_n}$-flat dimensions} of $M \in \rmod$ and $N \in \modr$ as
\begin{align*}
\coresdim_{\fp^{\perp_1}_n}(M) & & \text{and} & & \resdim_{{}^{\top_1}\fp_n}(N),
\end{align*}
then these are not stable in general\footnote{The $\text{FP}_n$-injective dimension may be defined differently in the literature, in terms of the vanishing of the functors $\Ext_R^{d+1}(-,M)$ (see for instance \cite[Def. 4.5]{bravo-parra}). If $\coresdim_{\fp^{\perp_1}_n}(-)$ is stable, then both definitions coincide. A similar remark applies to the $\text{FP}_n$-flat dimension.}. By Remarks \ref{rmk:stable1}, \ref{rmk:stable2} and \cite[Thms. 5.5 \& 5.6]{bravo-perez}, the following are equivalent for $n > 1$:
\begin{enumerate}[(a)]
\item $R$ is left $n$-coherent.

\item $\coresdim_{\fp^{\perp_1}_n}(-)$ is stable.

\item $\resdim_{{}^{\top_1}\fp_n}(-)$ is stable.
\end{enumerate}
In this case,
\[
\coresdim_{\fp^{\perp_1}_n}(-) = \mathsf{ad}(-) \ \text{ and } \ \resdim_{{}^{\top_1}\fp_n}(-) = \mathsf{ld}(-).
\]
~\
\end{remark}


\subsection*{Global absolutely clean and global level dimensions of a ring}

The left and right global absolutely clean dimensions of a ring, and their level counterparts, are defined and characterized in the following two propositions.

\begin{proposition}[global absolutely clean dimensions]\label{prop-abs-dims}
The following numbers are equal for any ring $R$:
\begin{enumerate}[(1)]
\item $\textnormal{sup}\{\,\mathsf{ad}(M) \ |\, M \in \rmod\}$.
\item $\textnormal{sup}\{\,\mathsf{pd}(F) \ |\, F \in \fp_{\infty}\}$.
\item $\textnormal{sup}\{\,d \geq 0 \ |\,  \Ext_R^{d}(F,M) \neq 0 \,\textnormal{ for some } F \in \fp_{\infty} \, \text{and} \, M \in \rmod \}$.
\end{enumerate}
Thus we may denote this number (possibly $\infty$) by $$\lacdim(R)$$ and call it the \textbf{left global absolutely clean dimension} of $R$. There is an obvious analog for right $R$-modules, called the \textbf{right global absolutely clean dimension} of $R$, and we may denote this number by $$\racdim(R).$$
\end{proposition}

\begin{proof}
By Lemma \ref{lemma-abs clean dimension lemma}, to have $\mathsf{ad}(M) = d$ means, first, that $\Ext_R^{d+i}(F,M) = 0$ for all $i>0$ and all $F \in \fp_{\infty}$,  and second, that there exists $F \in \fp_{\infty}$ such that $\Ext_R^{d}(F,M) \neq 0$. The previous assertion has the harmless exception of when $M = 0$ and $d = 0$\footnote{If $d = 0$, then $\Ext_R^{0}(F,M)$ is interpreted as $\Hom_R(F,M)$.}. The equality of  (1) and (3) follows. On the other hand, equality of  the numbers in  (2) and (3) follows from the analogous familiar fact about projective dimensions. For example, see \cite[pd Lem. 4.1.6]{weibel}.
\end{proof}

We also have similar statements  for level dimensions.

\begin{proposition}[global level dimensions]\label{prop-level-dims}
The following numbers  are equal for any ring $R$:
\begin{enumerate}[(1)]
\item $\textnormal{sup}\{\,\mathsf{ld}(N) \ |\, N \in \modr\}$.
\item $\textnormal{sup}\{\,\mathsf{fd}(F) \ |\, F \in \fp_{\infty}\}$.
\item $\textnormal{sup}\{\,d \geq 0 \ |\,  \Tor^d_R(N,F) \neq 0 \,\textnormal{ for some } F \in \fp_\infty \textnormal{ and } N \in\modr \}$.
\end{enumerate}
Thus we may denote this number (possibly $\infty$) by $$\rldim(R)$$ and call it the \textbf{right global level dimension} of $R$. Again there is an analogous statement for left $R$-modules. We denote this number by $$\lldim(R),$$ and call it the \textbf{left global level dimension} of $R$.
\end{proposition}

\begin{proof}
The equality of (1) and (3) in the proposition follows from the equivalence of statements (a) and (c) of the level dimension Lemma~\ref{lemma-level dimension lemma}.
On the other hand, the equality of the numbers in (2) and (3) follows from a fundamental fact about flat  dimensions. For example, see \cite[fd Lem. 4.1.10]{weibel}.
\end{proof}

\begin{lemma}\label{lemma-pd-fd-FP}
If $F \in \fp_{\infty}$, then $\mathsf{fd}(F) = \mathsf{pd}(F)$.
\end{lemma}

\begin{proof}
We always have $\mathsf{fd}(F) \leq \mathsf{pd}(F)$. To show $\mathsf{pd}(F) \leq \mathsf{fd}(F)$, we assume that $\mathsf{fd}(F) = d < \infty$, and write an exact sequence $$0 \xrightarrow{} M_d \xrightarrow{} P_{d-1} \xrightarrow{} \cdots \xrightarrow{} P_1 \xrightarrow{} P_0 \xrightarrow{} F \xrightarrow{} 0$$  where each $P_i$ is a  finitely generated free left $R$-module. Then $M_d$ must be flat. It also must be of type $\textrm{FP}_{\infty}$. So $M_d$ is a finitely presented flat left $R$-module, and hence projective by \cite[Prop. 3.2.12]{enochs-jenda-book}.
\end{proof}

The previous lemma implies that the numbers listed in Propositions \ref{prop-abs-dims} and \ref{prop-level-dims} all coincide, and thus we have the following result.

\begin{theorem}\label{theorem-global-abs-lev-dim}
For a general ring $R$, we have
\[
\lacdim(R)= \rldim(R). 
\]
That is, the following numbers coincide for any ring $R$:
\begin{enumerate}[(1)]
\item $\textnormal{sup}\{\,\mathsf{ad}(M) \ |\, M \in \rmod\}$.
\item $\textnormal{sup}\{\,\mathsf{ld}(N) \ |\, N \in \modr\}$.
\item $\textnormal{sup}\{\,\mathsf{pd}(F) \ |\, F \in\fp_\infty \}$.
\item $\textnormal{sup}\{\,\mathsf{fd}(F) \ |\, F \in\fp_\infty\}$.
\item $\textnormal{sup}\{\,d \geq 0 \ |\,  \Ext_R^{d}(F,M) \neq 0 \,\textnormal{ for some } M \in \rmod  \textnormal{ and } F \in \fp_{\infty} \}$.
\item $\textnormal{sup}\{\,d \geq 0 \ |\,  \Tor^d_R(N,F) \neq 0 \,\textnormal{ for some } N \in \modr  \textnormal{ and } F \in \fp_{\infty} \}$.
\end{enumerate}
On the other hand, we also have
\[
\racdim(R)= \lldim(R).
\]
\end{theorem}

The following result is immediate from the fact that level and flat right  $R$-modules coincide whenever $R$ is left coherent \cite[Coroll.~2.11]{bravo-gillespie-hovey}.

\begin{corollary}\label{cor-weak-global-FP-dim}
For a general ring $R$, we have
\[
\lacdim(R)= \rldim(R) \leq \mathsf{w.dim}(R)
\]
with equality if $R$ is left coherent, where $\mathsf{w.dim}(R)$ denotes the weak global dimension of $R$. \\
\end{corollary}

\begin{remark}
Combining Theorem \ref{theorem-global-abs-lev-dim} and Corollary \ref{cor-weak-global-FP-dim} recovers the known fact that the \textbf{left} (resp. \textbf{right}) \textbf{global FP-injective dimension} of $R$ coincides with its weak global dimension whenever $R$ is left (resp. right) coherent (see \cite[Thm. 3.3]{stenstrom-fp}). This in turn recovers the fact that the \textbf{left (resp. right) global dimension} of $R$ coincides with its weak global  dimension whenever $R$ is left (resp. right) Noetherian.

Some examples clarifying the inequality in Corollary \ref{cor-weak-global-FP-dim} appear below in Examples \ref{example-inequal} and \ref{example-inequal2}.
\end{remark}

There is also an interesting consequence relating to the class of $n$-hereditary rings studied in \cite[Def. 3.1]{bravo-parra} and \cite[Def. 3.1]{zhu}. A ring $R$ is left $n$-hereditary if every submodule of type $\text{FP}_{n-1}$ of a finitely generated projective left $R$-module is also a projective left $R$-module. The following is  immediate from  Theorem \ref{theorem-global-abs-lev-dim} along with \cite[Lem. 3.2 \& Coroll. 3.12]{bravo-parra} and \cite[Thm. 2.4]{bravo-perez}, or \cite[(1) $\Leftrightarrow$ (5) in Thm. 3.2]{zhu}.

\begin{corollary}\label{cor-n-hered}
For every left $n$-hereditary ring $R$, we have
\[
\lacdim(R) = \rldim(R) \leq 1.
\]
\end{corollary}

In the case where $R$ is isomorphic to its opposite $R^{op}$, we get the following from Theorem \ref{theorem-global-abs-lev-dim} and Proposition \ref{prop-left-self-abs-clean-ring} (which will be proved independently below). This applies, for instance, to group algebras $R=kG$, where $G$ is a group and $k$ is a  commutative ring. It also applies, in particular, to commutative rings.

\begin{corollary}\label{cor-global dim commutative equality}
Let $R$ be a ring which is isomorphic to its opposite $R^{op}$. Then we have
\[
\mathsf{l.gl.ad}(R) = \mathsf{r.gl.ad}(R)=\mathsf{l.gl.ld}(R) = \mathsf{r.gl.ld}(R).
\]
In this case, we can refer to the common value as the global absolutely clean (or level) dimension of $R$, and denote it by $\mathsf{gl.ad}(R)$ (= $\mathsf{gl.ld}(R)$). Furthermore, if this dimension is finite then it coincides with both $\mathsf{ad}({}_RR)$ and $\mathsf{ad}( R_R)$ , the left and right self-absolutely clean dimensions of $R$, respectively.
\end{corollary}

\begin{proof}
Fix an isomorphism $R\cong R^{op}$, equivalently an anti-isomorphism $\sigma:R\to R$. This induces an exact equivalence between left and right $R$-modules. Under this equivalence, left $\fp_\infty$-modules correspond to right $\fp_\infty$-modules, and projective dimensions are preserved. Hence
\[
\mathsf{l.gl.ad}(R) = \mathsf{r.gl.ad}(R).
\]
By Theorem~\ref{theorem-global-abs-lev-dim}, we also have
\[
\mathsf{l.gl.ad}(R)= \mathsf{r.gl.ld}(R)
\quad\text{and}\quad
\mathsf{r.gl.ad}(R)=\mathsf{l.gl.ld}(R).
\]
Combining these equalities gives the desired result.

Finally, if this common value is finite, Proposition~\ref{prop-left-self-abs-clean-ring} gives
\[
\mathsf{l.gl.ad}(R)=\mathsf{ad}({}_RR).
\]
Applying the same argument to $R^{op}$, and using $R\cong R^{op}$, gives the corresponding equality on the right. \\
\end{proof}

\begin{example}\label{example-inequal}
The inequality in Corollary \ref{cor-weak-global-FP-dim} may be strict. Consider for instance the 2-coherent (and non-coherent) commutative ring $R := k[x_1, x_2, \dots] / (x_i x_j)_{i, j \geq 1}$ with $k$ a field, from \cite[Ex. 1.3]{bravo-perez}. Thus, $\fp_1\supsetneq \fp_2 = \fp_\infty$. It is known from \cite[Prop. 2.5]{bravo-gillespie-hovey} that $\fp_\infty$ is the class of all finitely generated free $R$-modules. So,
\[
\mathsf{gl.ad}(R) = \mathsf{gl.ld}(R) = \textnormal{sup}\{\,\mathsf{pd}(F) \ |\, F \in\fp_\infty \} = 0.
\]
On the other hand, the class of flat $R$-modules is strictly contained in $\lvr = \modr$, since otherwise $R$ would be coherent by \cite[Coroll. 2.11]{bravo-gillespie-hovey}. Therefore,
\[
\mathsf{w.dim}(R) > 0 = \mathsf{gl.ad}(R) = \mathsf{gl.ld}(R).
\]
\end{example}

\begin{example}\label{example-inequal2}
On the other hand,  there are non-coherent rings $R$ for which $$\lacdim(R)= \rldim(R) = \mathsf{w.dim}(R).$$ Let $R$ be a non-coherent commutative ring with a non-unit non-zero divisor such that $\mathsf{w.dim}(R) = 1$. By \cite[Ex. 6.5]{Costa94}, $R$ is a $(2,1)$-ring but not a $(1,1)$-ring. Let us recall that a ring $R$ is an \textbf{$\bm{(n,d)}$-ring} if $\mathsf{pd}(F) \leq d$ for every $F \in \fp_n$. By \cite[Thm. 2.2]{Costa94}, $R$ is 2-coherent. Thus, $\fp_\infty = \fp_2$ and
\[
\mathsf{gl.ad}(R) = \mathsf{gl.ld}(R) = \textnormal{sup}\{\,\mathsf{pd}(F) \ |\, F \in\fp_\infty \} \leq 1 = \mathsf{w.dim}(R).
\]
On the other hand, since $R$ has a non-unit non-zero divisor, it is known also from \cite[Ex. 6.5]{Costa94} that $R$ is not a $(2,0)$-ring. It then follows in this case that
\[
\textnormal{sup}\{\,\mathsf{pd}(F) \ |\, F \in\fp_\infty \} > 0,
\]
and hence $\mathsf{gl.ad}(R) = \mathsf{gl.ld}(R) = 1 = \mathsf{w.dim}(R)$. A particular example of  a ring with all of these properties is $R := \mathbb{Z} \oplus (\bigoplus_{i\geq 1} \mathbb{Z}/2\mathbb{Z})$ with component-wise addition, and multiplication defined by $(m,(a_i))\cdot(n,(b_i)) := (mn, (mb_i)+(na_i)+(a_ib_i))$. See \cite[Ex. 2.3]{kabbaj-mahdou} and \cite[Ex. 9, App. A]{bravo-parra}.
\end{example}

\begin{example}\label{example-inequal3}
Let $\varphi \colon R \to S$ be a ring homomorphism. Recall that there is an associated adjoint triple $(\varphi_!, \varphi^\ast, \varphi_\ast)$ of additive functors, where:
\begin{enumerate}[$\bullet$]
\item[$\bullet$] $\varphi_! \colon \rmod \to {}_S\mathsf{Mod}$ is the extension of scalars functor given by $\varphi_! := S_R \otimes_R -$.

\item[$\bullet$] $\varphi^\ast \colon {}_S\mathsf{Mod} \to \rmod$ is the restriction of scalars functor, where for every $N \in {}_S\mathsf{Mod}$, $\varphi^\ast(N)$ is the abelian group $N$ with the $R$-module structure given by $r \cdot x := \varphi(r) \cdot x$ for every $r \in R$ and $x \in N$. In particular, with this left action and its right counterpart, $S$ can be regarded as a left and right $R$-module.

\item[$\bullet$] $\varphi_\ast \coloneqq {\rm Hom}_R({}_R S,\sim) \colon \rmod \to {}_S\mathsf{Mod}$ is the coextension of scalars functor.
\end{enumerate}
By abuse of notation, we consider the previous functors $\varphi_!$, $\varphi^\ast$ and $\varphi_\ast$ also on right modules. The following assertions hold:
\begin{enumerate}[(i)]
\item If $\varphi$ makes $S$ a faithfully flat right $R$-module, then $F \in \rmod$ is of type $\text{FP}_\infty$ if, and only if, $\varphi_!(F)$ is of type $\text{FP}_\infty$ in ${}_S\mathsf{Mod}$. This follows by applying \cite[Thm. 2.1.9]{glaz}\footnote{This result is stated for commutative rings. After a careful revision, we can assert that it also holds for homomorphisms between non-commutative rings.} inductively. 

\item If $\varphi$ makes $S$ a flat right $R$-module and $\mathsf{ad}(M) \leq d$ for $M \in {}_S\mathsf{Mod}$, then $\mathsf{ad}(\varphi^\ast(M)) \leq d$. This can be deduced from \cite[Coroll. 10.74]{rotman}.

\item If $\varphi$ makes $S$ a flat right $R$-module and $\mathsf{ld}(N) \leq d$ for $N \in \mathsf{Mod}_S$, then $\mathsf{ld}(\varphi^\ast(N)) \leq d$. This can be deduced from \cite[Coroll. 10.72]{rotman}.
\end{enumerate}
On the other hand, if $\varphi$ makes $S$ a finitely generated and projective left $R$-module, then the following statements are also valid:
\begin{enumerate}[(i)]
\item[(iv)] If $F \in {}_S\mathsf{Mod}$ is of type $\text{FP}_\infty$, then $\varphi^\ast(F)$ is of type $\text{FP}_\infty$ in $\rmod$.

\item[(v)] $\varphi_!(N) \in \mathsf{L}_S$ for every $N \in \mathsf{L}_R$. (Follows by \cite[Coroll. 10.72]{rotman}).

\item[(vi)] $\varphi_\ast(M) \in {}_S\mathsf{AC}$ for every $M \in {}_R\mathsf{AC}$. (Follows by \cite[Coroll. 10.75]{rotman}).
\end{enumerate}
\end{example}

\begin{example}\label{example-inequal4}
Let $$T = \left( \begin{array}{cc} A & 0 \\ U & B \end{array} \right)$$ be a triangular matrix ring, where $A$ and $B$ are rings and $U$ is a $(B,A)$-bimodule. In the category of left $T$-modules, objects can be described as triples $M = (M_1,M_2)_{\varphi^M}$ where $M_1 \in {}_A\mathsf{Mod}$, $M_2 \in {}_B\mathsf{Mod}$ and $\varphi^M \colon U \otimes_A M_1 \to M_2$ is a $B$-homomorphism. On the other hand, $T$-homomorphisms $f \colon (M_1,M_2)_{\varphi^M} \to (N_1,N_2)_{\varphi^N}$ are pairs $(f_1,f_2)$ where $f_1 \colon M_1 \to N_1$ is an $A$-homomorphism and $f_2 \colon M_2 \to N_2$ is a $B$-homomorphism, such that $f_2 \circ \varphi^M = \varphi^N \circ (U \otimes_A f_1)$. The category $\mathsf{Mod}_T$ of right $T$-modules has a similar characterization\footnote{Objects are triples $M = (M_1,M_2)_{\varphi^M}$ where $M_1 \in \mathsf{Mod}_A$, $M_2 \in \mathsf{Mod}_B$ and $\varphi^M \colon M_2 \otimes_B U \to M_1$ is an $A$-homomorphism}.

Consider the classes of left $T$-modules, left $A$-modules and left $B$-modules of type $\text{FP}_\infty$, denoted by ${}_T\fp_\infty$, ${}_A\fp_\infty$ and ${}_B\fp_\infty$, respectively. Suppose that $U$ is flat as a right $A$-module, and projective and finitely generated as a left $B$-module. We prove the following relations between (global) absolutely clean and level dimensions in ${}_B\mathsf{Mod}$, ${}_A\mathsf{Mod}$ and ${}_T\mathsf{Mod}$, and their corresponding counterparts in $\mathsf{Mod}_B$, $\mathsf{Mod}_A$ and $\mathsf{Mod}_T$: \\
\begin{enumerate}[(i)]
\item For every $M = (M_1,M_2)_{\varphi} \in {}_T\mathsf{Mod}$ and $N = (N_1,N_2)_{\psi} \in \mathsf{Mod}_T$, one has the inequalities
\[
\sup\{ \mathsf{ad}(M_1), \mathsf{ad}(M_2) \} \leq \mathsf{ad}(M) \leq \sup\{ \mathsf{ad}(M_1), \mathsf{ad}(M_2) + 1 \}
\]
and
\[
\sup\{ \mathsf{ld}(N_1), \mathsf{ld}(N_2) \} \leq \mathsf{ld}(N) \leq \sup\{ \mathsf{ld}(N_1), \mathsf{ld}(N_2) + 1 \}.
\]

\item The following inequalities involving global dimensions hold:
\[
\sup\{ \mathsf{l.gl.ad}(A), \mathsf{l.gl.ad}(B) \} \leq \mathsf{l.gl.ad}(T) \leq \sup\{ \mathsf{l.gl.ad}(A), \mathsf{l.gl.ad}(B) + 1 \}
\]
and
\[
\sup\{ \mathsf{r.gl.ld}(A), \mathsf{r.gl.ld}(B) \} \leq \mathsf{r.gl.ld}(T) \leq \sup\{ \mathsf{r.gl.ld}(A), \mathsf{r.gl.ld}(B) + 1 \}.
\]

\item If in particular $T = T(R) = \left( \begin{array}{cc} R & 0 \\ R & R \end{array} \right)$, then
\[
\mathsf{l.gl.ad}(T(R)) = \mathsf{l.gl.ad}(R) + 1 \ \text{ and } \ \mathsf{r.gl.ld}(T(R)) = \mathsf{r.gl.ld}(R) + 1.
\]
\mbox{}
\end{enumerate}
\begin{itemize}
\item Let us first show assertion (i). Suppose that $\mathsf{ad}(M) = d < \infty$, and let $F \in {}_A\fp_\infty$. By \cite[Lem. 3.2 (3)]{Mao20}, there is a natural isomorphism
\[
\textnormal{Ext}^{d+1}_A(F,M_1) \cong \textnormal{Ext}^{d+1}_T\left( \left( \begin{array}{c} F \\ U \otimes_A F \end{array} \right), \left( \begin{array}{c} M_1 \\ M_2 \end{array} \right) \right).
\]
We can note that $(F, U \otimes_A F)_{{\rm id}_{U \otimes_A F}} \in {}_T\fp_\infty$. Indeed, let
\[
\cdots \to P_1 \to P_0 \to F \to 0
\]
be a finitely generated and free resolution of $F$ in ${}_A\mathsf{Mod}$. Since $U_A$ is flat, we have the exact complex
\[
\cdots \to U_A \otimes_A P_1 \to U_A \otimes_A P_0 \to U_A \otimes_A F \to 0
\]
in ${}_B\mathsf{Mod}$. This yields an exact complex
\[
\cdots \to \left( \begin{array}{c} P_1 \\ U \otimes_A P_1 \end{array} \right)_{{\rm id}_{U \otimes_A P_1}} \to \left( \begin{array}{c} P_0 \\ U \otimes_A P_0 \end{array} \right)_{{\rm id}_{U \otimes_A P_0}} \to \left( \begin{array}{c} F \\ U \otimes_A F \end{array} \right)_{{\rm id}_{U \otimes_A F}} \to 0
\]
in ${}_T\mathsf{Mod}$, where each $(P_k, U \otimes_A P_k)_{{\rm id}_{U \otimes_A P_k}}$ is projective and finitely generated by \cite[Thm. 3.1]{HaghanyVaradarajan00} and  \cite[Ex. 1C-(b)]{GoodearlWarfield04}. Then, $(F, U \otimes_A F)_{{\rm id}_{U \otimes_A F}} \in {}_T\fp_\infty$\footnote{One can also use \cite[Prop. 1]{triangular-matrix}, where the authors work with the class $\fp_n$ instead, assuming that $U_A$ is projective. Since this reference is in Chinese, we have provided a self-contained proof here for the reader's convenience.}, and so $\textnormal{Ext}^{d+1}_A(F,M_1) = 0$. Since $F \in {}_A\fp_\infty$ is arbitrary, we have by Lemma \ref{lemma-abs clean dimension lemma} that
\[
\mathsf{ad}(M_1) \leq d.
\]

Now let $F \in {}_B\fp_\infty$. By \cite[Lem. 3.2 (2)]{Mao20}, we have a natural isomorphism
\[
\textnormal{Ext}^{d+1}_B(F,M_2) \cong \textnormal{Ext}^{d+1}_T\left( \left( \begin{array}{c} 0 \\ F \end{array} \right)_{0}, \left( \begin{array}{c} M_1 \\ M_2 \end{array} \right) \right).
\]
Using the previous arguments, one can similarly deduce from a finitely generated projective resolution of $F$ the existence of a finitely generated projective resolution of $(0, F)_0$, that is, $(0, F)_0 \in {}_T\fp_\infty$\footnote{One can also use \cite[Prop. 1]{triangular-matrix}.}. Then, $\textnormal{Ext}^{d+1}_B(F,M_2) = 0$, and so by Lemma \ref{lemma-abs clean dimension lemma} again we get
\[
\mathsf{ad}(M_2) \leq d.
\]
Hence,
\[
\sup\{ \mathsf{ad}(M_1), \mathsf{ad}(M_2) \} \leq \mathsf{ad}(M).
\]
In order to show the remaining inequality, assume that $\mathsf{ad}(M_1) = d_1 < \infty$ and $\mathsf{ad}(M_2) = d_2 < \infty$ (otherwise the proof is trivial), and let $d = \sup\{ d_1, d_2 + 1 \}$. Let $F = (F_1,F_2)_{\phi} \in {}_T\fp_\infty$, and consider the following short exact sequence in ${}_T\mathsf{Mod}$:
\begin{align}
0 & \to \left( \begin{array}{c} 0 \\ U \otimes_A F_1 \end{array} \right)_0 \xrightarrow{{\scriptsize (0, ({\rm id}, \, \phi))}} \left( \begin{array}{c} F_1 \\ (U \otimes_A F_1) \oplus F_2 \end{array} \right)_{({\rm id}, \, 0)} \xrightarrow{{\scriptsize ({\rm id}, (\phi, \, - {\rm id}))}} \left( \begin{array}{c} F_1 \\ F_2 \end{array} \right)_{\phi} \to 0. \label{eq:sec1}
\end{align}
The middle term is the coproduct $\left( \begin{array}{c} F_1 \\ U \otimes_A F_1 \end{array} \right) \oplus \left( \begin{array}{c} 0 \\ F_2 \end{array} \right)$. Then, we have the exact sequence
\[
{\rm Ext}^{d}_T\left(\left( \begin{array}{c} 0 \\ U \otimes_A F_1 \end{array} \right), \left( \begin{array}{c} M_1 \\ M_2 \end{array} \right)\right) \to {\rm Ext}^{d+1}_T\left( \left( \begin{array}{c} F_1 \\ F_2 \end{array} \right), \left( \begin{array}{c} M_1 \\ M_2 \end{array} \right)\right) \to
\]
\[
\to {\rm Ext}^{d+1}_T\left( \left( \begin{array}{c} F_1 \\ U \otimes_A F_1 \end{array} \right), \left( \begin{array}{c} M_1 \\ M_2 \end{array} \right)\right) \oplus {\rm Ext}^{d+1}_T\left( \left( \begin{array}{c} 0 \\ F_2 \end{array} \right), \left( \begin{array}{c} M_1 \\ M_2 \end{array} \right)\right).
\]
On the one hand, by \cite[Lem. 3.2 (2)]{Mao20} we have that
\[
{\rm Ext}^{d}_T\left(\left( \begin{array}{c} 0 \\ U \otimes_A F_1 \end{array} \right), \left( \begin{array}{c} M_1 \\ M_2 \end{array} \right)\right) \cong {\rm Ext}^{d}_B(U \otimes_A F_1, M_2).
\]
Since $F \in {}_T\fp_\infty$, there is a finitely generated projective resolution
\[
\cdots \to \left( \begin{array}{c} P^1_1 \\ P^1_2 \end{array} \right) \to \left( \begin{array}{c} P^0_1 \\ P^0_2 \end{array} \right) \to \left( \begin{array}{c} F_1 \\ F_2 \end{array} \right) \to 0,
\]
from which we have that $\cdots \to P^1_1 \to P^0_1 \to F_1 \to 0$ is a finitely generated projective resolution of $F_1$ (by \cite[Thm. 3.1]{HaghanyVaradarajan00} and  \cite[Ex. 1C-(b)]{GoodearlWarfield04}). Since $F_1 \in {}_A\mathsf{FP}_\infty$, we can choose a finitely generated free resolution of $F_1$, with each $P^k_1 \simeq A^{m_k}$. Using the assumption that ${}_B U_A$ is finitely generated and projective in ${}_B\mathsf{Mod}$ and flat in $\mathsf{Mod}_A$, we have the exact sequence
\[
\cdots \to U \otimes_A A^{m_1} \simeq {}_B U^{m_1} \to U \otimes_A A^{m_0} \simeq {}_B U^{m_0} \to U \otimes_A F_1 \to 0,
\]
where each ${}_B U^{m_k}$ is finitely generated and projective in ${}_B\mathsf{Mod}$. Hence, $U \otimes_A F_1 \in {}_B\fp_\infty$, and since $d > d_2$ we get by Lemma \ref{lemma-abs clean dimension lemma} that
\[
{\rm Ext}^{d}_T\left(\left( \begin{array}{c} 0 \\ U \otimes_A F_1 \end{array} \right), \left( \begin{array}{c} M_1 \\ M_2 \end{array} \right)\right) = 0.
\]
On the other hand,
\[
{\rm Ext}^{d+1}_T\left( \left( \begin{array}{c} F_1 \\ U \otimes_A F_1 \end{array} \right), \left( \begin{array}{c} M_1 \\ M_2 \end{array} \right)\right) \cong {\rm Ext}^{d+1}_A(F_1, M_1) = 0
\]
by Lemma \ref{lemma-abs clean dimension lemma}, since $F_1 \in {}_A\fp_\infty$ and $d \geq d_1$. It remains to check that
\begin{align}
{\rm Ext}^{d+1}_T\left( \left( \begin{array}{c} 0 \\ F_2 \end{array} \right), \left( \begin{array}{c} M_1 \\ M_2 \end{array} \right)\right) & \cong {\rm Ext}^{d+1}_B(F_2,M_2) = 0, \label{eq1}
\end{align}
for which we need to show that $F_2 \in {}_B\fp_\infty$. Consider the previous short exact sequence \eqref{eq:sec1}. Since $U \otimes_A F_1 \in {}_B\fp_\infty$, we get that $(0, U \otimes_A F_1) \in {}_T\fp_\infty$. Also, ${}_T \fp_\infty$ is closed under extensions and $(F_1, F_2) \in {}_T\fp_\infty$, and thus $(F_1, U \otimes_A F_1) \oplus (0, F_2) = (F_1, (U \otimes_A F_1) \oplus F_2) \in {}_T\fp_\infty$, which in turn implies that $(0, F_2) \in {}_T\fp_\infty$, since ${}_T\fp_\infty$ is closed under direct summands as well. Consider now an exact sequence
\[
\cdots \to \left( \begin{array}{c} Q^1_1 \\ Q^1_2 \end{array} \right)_{\varphi^1} \to \left( \begin{array}{c} Q^0_1 \\ Q^0_2 \end{array} \right)_{\varphi^0} \to \left( \begin{array}{c} 0 \\ F_2 \end{array} \right)_{0} \to 0,
\]
where each $(Q^i_1,Q^i_2)$ is finitely generated and projective in ${}_T\mathsf{Mod}$. The latter implies that there is an exact sequence of the form
\[
\cdots \to Q^1_2 / {\rm Im}(\varphi^1) \to Q^0_2 / {\rm Im}(\varphi^0) \to F_2 \to 0
\]
where each $Q^i_2 / {\rm Im}(\varphi^i)$ is finitely generated and projective, and hence $F_2 \in {}_B\fp_\infty$. Then, \eqref{eq1} holds, and so
\[
{\rm Ext}^{d+1}_T\left( \left( \begin{array}{c} F_1 \\ F_2 \end{array} \right), \left( \begin{array}{c} M_1 \\ M_2 \end{array} \right)\right) = 0
\]
for every $(F_1, F_2) \in {}_T \fp_\infty$. Hence, by Lemma \ref{lemma-abs clean dimension lemma} again, we obtain that
\[
\mathsf{ad}(M) \leq d.
\]

The inequality for level dimensions follows similarly, but citing \cite[Lem. 3.5 (2) \& (3)]{Mao20} and Lemma \ref{lemma-level dimension lemma} instead.

\item For the inequalities on global dimension, it suffices to show the first one by Theorem \ref{theorem-global-abs-lev-dim}. Given $M_1 \in {}_A\mathsf{Mod}$ and $M_2 \in {}_B\mathsf{Mod}$, note that $(M_1,0)$ and $({\rm Hom}_B(U,M_2),M_2)$ belong to ${}_T\mathsf{Mod}$. Then, we get
\begin{align*}
\lacdim(A) & = \sup\{ \mathsf{ad}(M_1) \ |\, M_1 \in {}_A\mathsf{Mod} \} \\
& \leq \sup\{ \mathsf{ad}(M_1,0) \ |\, M_1 \in {}_A\mathsf{Mod} \} \\
& \leq \sup\{ \mathsf{ad}(M) \ |\, M \in {}_T\mathsf{Mod} \} = \lacdim(T), \\
\lacdim(B) & = \sup\{ \mathsf{ad}(M_2) \ |\, M_2 \in {}_B\mathsf{Mod} \} \\
& \leq \sup\{ \mathsf{ad}({\rm Hom}_B(U,M_2),M_2)  \ |\, M_2 \in {}_B\mathsf{Mod} \} \\
& \leq \sup\{ \mathsf{ad}(M) \ |\, M \in {}_T\mathsf{Mod} \} = \lacdim(T).
\end{align*}
Thus,
\[
\sup\{ \lacdim(A), \lacdim(B) \} \leq \lacdim(T).
\]
Now let $M = (M_1,M_2) \in {}_T\mathsf{Mod}$. By part (i), we have
\[
\mathsf{ad}(M) \leq \sup\{ \mathsf{ad}(M_1), \mathsf{ad}(M_2) + 1 \} \leq \sup\{ \lacdim(A), \lacdim(B) + 1 \}.
\]
Hence,
\[
\lacdim(T) \leq \sup\{ \lacdim(A), \lacdim(B) + 1 \}.
\]

\item The equalities follows as \cite[Corolls. 3.4 (3) \& 3.7 (2)]{Mao20}.
\end{itemize}
\end{example}


\subsection*{Rings of finite global absolutely clean dimension}

We show now that if the common value $\lacdim(R)= \rldim(R)$ is finite, then it coincides with  $\mathsf{ad}({}_RR)$, the left self-absolutely clean dimension of $R$. This is a  generalization of \cite[Prop.~3.5]{stenstrom-fp}, which says that if a left coherent ring $R$ has finite weak global dimension, then this dimension  coincides with the  left self-FP-injective dimension of $R$.

\begin{proposition}\label{prop-left-self-abs-clean-ring}
If $\lacdim(R) < \infty$, then $\lacdim(R) = \mathsf{ad}({}_RR)$.
\end{proposition}

\begin{proof}
Of course, $\mathsf{ad}({}_RR) \leq  \lacdim(R)$. On the other hand, assume $\lacdim(R) = n < \infty$.  We will show that there is $F \in \fp_\infty$ such that $\Ext^n_R(F,{}_RR) \neq 0$. It then follows from the Absolutely Clean Dimension Lemma \ref{lemma-abs clean dimension lemma} that $\mathsf{ad}({}_RR) \geq n$.

By assumption, there does exist $F \in \fp_\infty$ having the property $\mathsf{pd}(F) =n$.  So there is a left $R$-module $M$ such that  $\Ext^n_R(F, M) \neq 0$. Write a short exact sequence
\[
0 \xrightarrow{} K \xrightarrow{} \bigoplus_{i\in I} {}_RR \xrightarrow{} M \xrightarrow{} 0
\]
where  $\bigoplus_{i\in I} {}_RR$ is free.  Then there is an induced exact sequence
\[
\Ext^n_R\Big(F,\bigoplus_{i\in I} {}_RR\Big) \xrightarrow{} \Ext^n_R(F, M) \xrightarrow{} \Ext^{n+1}_R(F,K) = 0,
\]
with the last group being 0, because $\mathsf{pd}(F) = n$. It follows that $\Ext^n_R(F,\bigoplus_{i\in I} {}_RR)$ is necessarily non-zero. Now
\[
\bigoplus_{i\in I} {}_RR \  = \varinjlim_{\textnormal{finite }S\subseteq  I} \left(\bigoplus_{i\in S} {}_RR\right),
\]
where the direct limit is taken over all finite subcoproducts. Using this along with the fact  that $F \in \fp_\infty$,  we get
\[
0 \neq \Ext^n_R\Big(F,\bigoplus_{i\in I} {}_RR \Big)\cong  \varinjlim_{\textnormal{finite }S\subseteq  I} \Ext^n_R\Big(F,\bigoplus_{i\in S} {}_RR \Big).
\]
It follows that $\Ext^n_R(F,\bigoplus_{i\in S} {}_RR) \neq 0$ for some finite subset  $S\subseteq I$.  Therefore, we have  $\Ext^n_R(F,{}_RR) \neq 0$.
\end{proof}


\section{$\text{FP}_{\infty}$-regular rings}\label{sec:FPinfty-regular}

In this section we present and characterize rings over which every left $R$-module of type $\text{FP}_\infty$ has finite projective dimension. As discussed in the Introduction, our characterizations are in terms of the relationship between the classes of degreewise, exact degreewise, differential graded, and exact differential graded complexes of absolutely clean left $R$-modules and level right $R$-modules. (See the last subsection in Section \ref{sec:prelims} to recall the definitions and notations we use for such complexes.) The results of this section recover those of \cite{IacobIyengar} for left  Noetherian rings, those of \cite{GillespieIacob} for left coherent rings, and expand upon the approach in \cite{lars-sergio-peder}.

\begin{definition}\label{def-FP-inf-regular}
A ring $R$ is called \textbf{left $\bm{\text{FP}_\infty}$-regular} if $\mathsf{pd}(F) < \infty$ for every $F \in \fp_\infty$ (or equivalently, $\mathsf{fd}(F) < \infty$ for every $F \in \fp_\infty$, see Lemma \ref{lemma-pd-fd-FP}). 
\end{definition}

\begin{remark}\label{rmk:descend_FP_infinity}
Note that if $R$ is left coherent, then it is left $\text{FP}_\infty$-regular if, and only if, it is left regular in the sense of \cite{GillespieIacob}.
\end{remark}

\begin{proposition}\label{prop:Grothendieck}
Let $R$ be a commutative ring, $S$ be a (not necessarily commutative) central algebra over $R$, and $\varphi \colon r \mapsto 1_S \cdot r$ be the canonical ring homomorphism from $R$ to $S$. Suppose that $S$ is a faithfully flat $R$-module. If $S$ is left $\text{FP}_\infty$-regular, then $R$ is $\text{FP}_\infty$-regular.
\end{proposition}

\begin{proof}
Let $F$ be an $R$-module of type $\text{FP}_\infty$. By Example \ref{example-inequal3} (i), we have that $\varphi_!(F)$ is an $S$-module of type $\text{FP}_\infty$, with finite projective dimension, say $\mathsf{pd}(\varphi_!(F)) = m < \infty$, since $S$ is $\text{FP}_\infty$-regular. Now consider a partial finitely generated and free resolution of $F$, say
\[
0 \to K_m \to P_{m-1} \to \cdots \to P_1 \to P_0 \to F \to 0
\]
with $P_k$ projective for every $0 \leq k \leq m-1$ and $K_m$ finitely presented. Since the functor $\varphi_! := S_R \otimes_R -$ is exact, we obtain the exact sequence
\[
0 \to \varphi_!(K_m) \to \varphi_!(P_{m-1}) \to \cdots \to \varphi_!(P_1) \to \varphi_!(P_0) \to \varphi_!(F) \to 0.
\]
Note that each $\varphi_!(P_k)$ is projective as an $S$-module. Then, $\varphi_!(K_m)$ is projective, which in turn implies that $K_m$ is flat by \cite[Prop. 6 in \S\,3 of Ch. I]{Bourbaki}. Since $K_m$ is already finitely presented, we have that $K_m$ is actually projective. Hence, $\mathsf{pd}(F) \leq m$, and thus every $R$-module of type $\text{FP}_\infty$ has finite projective dimension, that is, $R$ is $\text{FP}_\infty$-regular.
\end{proof}

\begin{remark}\label{rmk:Grothendieck}
From Proposition \ref{prop:Grothendieck}, we can obtain \cite[Corolls. 2.15 \& 2.16]{shaul}. These results, in turn, generalize an important result of Grothendieck, namely, that if $\varphi \colon (R,\mathfrak{m}) \to (S,\mathfrak{n})$ is a faithfully flat homomorphism of commutative local rings with $S$ regular, then $R$ is regular (see \cite[Prop. 17.3.3(i)]{grothendieck}). 
\end{remark}

\begin{example}\label{ex:reg_ring-inf_dim}
Clearly, if $\lacdim(R) < \infty$, then $R$ is a left $\text{FP}_{\infty}$-regular ring satisfying $\lacdim(R) = \rldim(R) =  \mathsf{ad}({}_RR)$, by Theorem \ref{theorem-global-abs-lev-dim} and Proposition \ref{prop-left-self-abs-clean-ring}. In particular, the left $n$-hereditary rings of Corollary \ref{cor-n-hered} are $\text{FP}_\infty$-regular.

On the other hand, left $\text{FP}_\infty$-regular rings need not satisfy $\lacdim(R) < \infty$. For instance, if $R$ is a commutative Noetherian ring, we have that $\mathsf{gl.ad}(R)$ coincides with the usual global dimension of $R$, and an $\text{FP}_\infty$-regular ring is nothing more than a  regular ring in the usual (commutative Noetherian) sense. There are famous examples of (commutative Noetherian) regular rings with infinite global dimension; see for instance the example of Nagata presented in \cite[Ex. 5.96]{lam}.
\end{example}

The following theorem gives our characterization of $\text{FP}_\infty$-regular rings. Let us first recall that a chain complex $I_\bullet \in \Ch(\rmod)$ of injective left $R$-modules is called \emph{AC-injective} if all chain maps $A_\bullet \to I_\bullet$ are null-homotopic whenever $A_\bullet  \in \widetilde{\rac}$. These complexes were studied in \cite{gillespie-models-for-hocats-of-injectives,gillespie-frontiers-china}. The idea is that the AC-injective complexes play the role of ``all complexes of injectives'' for non-coherent rings. Indeed, for a left coherent ring, a complex is AC-injective if and only if it is a complex of injective modules (see \cite[Lem. 6.10]{stovicek}). Moreover,  the chain homotopy category of all AC-injective complexes, denoted $K(\textnormal{AC-}Inj)$,  is compactly generated and equivalent to $\class{D}(\class{AC})$, the derived category of all absolutely clean (left) $R$-modules \cite[Thms. 4.4 \& 5.2]{gillespie-frontiers-china}.

Recall also that the $m$-th suspension of a complex $X_\bullet\in \Ch(\modr)$ is the complex $\Sigma^m(X_\bullet)$ with $[\Sigma^m(X_\bullet)]_k = X_{k-m}$ and with differentials $\partial^{\Sigma^m(X_\bullet)}_k = (-1)^m \partial^{X_\bullet}_{k-m}$ for every $k \in \mathbb{Z}$.

\begin{theorem}[Characterizations of $\text{FP}_\infty$-regular rings]\label{theo:FPinfty-regular-characterization}
The following assertions are equivalent for a ring $R$:
\begin{enumerate}[(a)]
\item $R$ is left $\text{FP}_\infty$-regular.

\item ${\rm dw}\,\widetilde{\lvr} = {\rm dg}\,\widetilde{\lvr}$.

\item ${\rm dw}\,\widetilde{\rac} = {\rm dg}\,\widetilde{\rac}$.

\item ${\rm ex}\,\widetilde{\lvr} = \widetilde{\lvr}$.

\item ${\rm ex}\,\widetilde{\rac} = \widetilde{\rac}$.

\item The class of all AC-injective complexes of left $R$-modules equals the class ${\rm dg}\,\widetilde{{}_R\mathsf{I}}$ of all dg-injective complexes.

\item The class of all exact AC-injective complexes of left $R$-modules equals the class $\widetilde{{}_R\mathsf{I}}$ of all categorically injective complexes.
\end{enumerate}
\end{theorem}

\begin{proof}
Let us first show that (b) and (d) are equivalent.
\begin{itemize}
\item (b) $\Rightarrow$ (d): Just take the intersection with the class of exact complexes in $\Ch(\modr)$ and apply Proposition \ref{prop:dg-complexes} to the hereditary complete cotorsion pair $(\lvr,\lvr^{\perp_1})$.

\item (d) $\Rightarrow$ (b): By \cite[Prop. 4.3]{gillespie-degreewise-model-strucs}, we know that $({\rm dg}\,\widetilde{\lvr},\widetilde{\lvr^{\perp_1}})$ is a complete cotorsion pair. So given $X_\bullet \in {\rm dw}\,\widetilde{\lvr}$, we can consider a short exact sequence $0 \to Y_\bullet \to L_\bullet \to X_\bullet \to 0$ in $\Ch(\modr)$ with $L_\bullet \in {\rm dg}\,\widetilde{\lvr}$ and $Y_\bullet \in \widetilde{\lvr^{\perp_1}}$. Since the cotorsion pair $(\lvr,\lvr^{\perp_1})$ is hereditary, we have that $Y_\bullet \in {\rm dw}\,\widetilde{\lvr} \cap \widetilde{\lvr^{\perp_1}} = {\rm ex}\,\widetilde{\lvr} \cap \widetilde{\lvr^{\perp_1}} = \widetilde{\lvr} \cap \widetilde{\lvr^{\perp_1}}$ by (d). Note also that $\widetilde{\lvr} \cap \widetilde{\lvr^{\perp_1}}$ is the class of contractible complexes with components in $\lvr \cap \lvr^{\perp_1}$. It then follows that $L_\bullet \to X_\bullet$ is a degreewise split epimorphism with contractible kernel, and hence a homotopy equivalence. From this we can conclude that every chain map from $X_\bullet$ to a complex in $\widetilde{\lvr^{\perp_1}}$ is null-homotopic, that is, $X_\bullet \in {\rm dg}\,\widetilde{\lvr}$.
\end{itemize}
In a similar way, one can show that (c) and (e) are equivalent. Now let us show the equivalence between (a) and (d).
\begin{itemize}
\item (a) $\Rightarrow$ (d): Let $L_\bullet$ be an exact complex of level right $R$-modules. Then, for each $m \in \mathbb{Z}$, the sequence $0\to Z_m(L_\bullet) \to L_m \to Z_{m-1}(L_\bullet) \to 0$ is exact with $L_m \in \lvr$. We want to show that $Z_m(L_\bullet) \in \lvr$. Now, the coproduct of all such sequences yields an exact sequence
\[
0 \to \bigoplus_{m \in \mathbb{Z}} Z_m(L_\bullet) \to \bigoplus_{m \in \mathbb{Z}} L_m \to \bigoplus_{m \in \mathbb{Z}} Z_{m-1}(L_\bullet)\to 0.
\]
Let us denote this sequence by $0 \to Z \to L \to Z \to 0$. Since $\lvr$ is closed under coproducts, it follows that $L$ is a level right $R$-module. On the other hand, since $\lvr$ is closed under direct summands and $Z_m(L_\bullet)$ is a direct summand of $Z$, the result will follow if we show that $Z$ is level, that is $\Tor_1^R(Z,M) = 0$, for each $M \in \fp_\infty$. But, for such a periodic exact sequence, we get that $\Tor_1^R(Z,M)\cong \Tor_{k+1}^R(Z,M)$, for each $k\geq 1$. So the result follows from the latter and (a).

\item (d) $\Rightarrow$ (a): The argument closely follows that of Remark 2.3 in \cite{lars-sergio-peder}. Let $M \in \fp_\infty$ and $N$ be any right $R$-module. Let $F_\bullet \to N \to 0$ be a flat resolution of $N$. Then, the canonical morphism $$\Phi \colon \bigoplus_{m \in \mathbb{Z}}\Sigma^m F_\bullet \to \prod_{m \in \mathbb{Z}}\Sigma^m F_\bullet$$ is a quasi-isomorphism (because only one summand/factor has non-zero homology in each degree) between complexes of level right $R$-modules (as $\lvr$ is closed under direct products and coproducts). Then, the mapping cone $C(\Phi)$ is an exact complex of level right $R$-modules, so by assumption it has level cycles. Therefore, $C(\Phi) \otimes M$ is an exact complex, and thus $\Phi \otimes M$ is a quasi-isomorphism, which shows the third isomorphism in the chain below:

\begin{align*}
\displaystyle\bigoplus_{m \in \mathbb{Z}}\Tor_m^R(N,M) & \cong \displaystyle\bigoplus_{m \in\mathbb{Z}}H_0(\Sigma^m F_\bullet \otimes_R M) \cong \displaystyle H_0\Big(\bigoplus_{m \in\mathbb{Z}}\Sigma^m F_\bullet \otimes_R M \Big) \\%
& \cong \displaystyle H_0\Big(\prod_{m \in \mathbb{Z}}\Sigma^m F_\bullet \otimes_R M \Big) \cong \displaystyle\prod_{m \in \mathbb{Z}}H_0(\Sigma^m F_\bullet \otimes_R M) \\
& \cong \displaystyle\prod_{m \in\mathbb{Z}}\Tor_m^R(N,M).
\end{align*}
The fourth isomorphism uses that $M$ is finitely presented (\cite[Prop. 4.44]{lam}).
It follows that $\Tor_m^R(N,M)$ is non-zero for only finitely many $m$ (where the finite bound may depend on $N$). The latter along with a standard argument implies that $M$ has finite flat dimension.

\item (d) $\Leftrightarrow$ (e): It easily follows from the complete duality pair $(\lvr,\rac)$.

\item (f) $\Rightarrow$ (g): Follows by intersecting with the class of exact complexes.

\item (e) $\Rightarrow$ (g): Assume ${\rm ex}\,\widetilde{\rac} = \widetilde{\rac}$. Let $I_\bullet$ be an exact AC-injective complex. Then $I_\bullet \in {\rm ex}\,\widetilde{\rac} = \widetilde{\rac}$. But $I_\bullet$ being AC-injective means all chain maps $A_\bullet \to I_\bullet$, with $A_\bullet \in \widetilde{\rac}$, are null-homotopic. In particular, the identity $I_\bullet \to I_\bullet$ is null-homotopic. Hence, $I_\bullet$ is contractible, and so in $\widetilde{{}_R\mathsf{I}}$.

\item (g) $\Rightarrow$ (e): Consider the AC-injective cotorsion pair $(\mathsf{V,F})$ from the proof of \cite[Thm. 4.8]{gillespie-models-for-hocats-of-injectives}. The properties of this pair and the class $\mathsf{V}$ mentioned below are also proved in \cite[Thm. 4.8]{gillespie-models-for-hocats-of-injectives}.

Using that $(\mathsf{V,F})$ is complete, for any complex $X_\bullet \in {\rm ex}\,\widetilde{\rac}$ there is a short exact sequence $0 \to X_\bullet \to I_\bullet \to V_\bullet \to 0$, with $I_\bullet$ an AC-injective complex and $V_\bullet \in \mathsf{V}$. Note that all complexes in $\mathsf{V}$ are exact since $\mathsf{F}$ contains all dg-injective complexes. Then $I_\bullet$ must also be exact, and so injective by hypothesis, hence $I_\bullet \in\mathsf{V}$ too. By the 2--out--of--3 property, since $\mathsf{V}$ is thick, $X_\bullet \in \mathsf{V} \cap {\rm dw}\widetilde{\rac} = \widetilde{\rac}$ by \cite[Thm. 4.8]{gillespie-models-for-hocats-of-injectives}.

\item (g) $\Rightarrow$ (f): Let $X_\bullet$ be an AC-injective complex, and consider a short exact sequence $0 \to I_\bullet \to E_\bullet \to X_\bullet \to 0$ where $E_\bullet$ is exact and $I_\bullet$ is dg-injective. We have $I_\bullet$, and hence $E_\bullet$, must  also  be AC-injective. By hypothesis, $E_\bullet \in \widetilde{{}_R\mathsf{I}}$. It follows that $X_\bullet$ must also be dg-injective.
\end{itemize}
\end{proof}

\begin{corollary}
If ${\rm ex}\,\widetilde{\mathsf{F}_R} = \widetilde{\mathsf{F}_R}$, or  equivalently ${\rm ex}\,\widetilde{\mathsf{P}_R} = \widetilde{\mathsf{P}_R}$, then ${\rm ex}\,\widetilde{\lvr} = \widetilde{\lvr}$.
\end{corollary}

\begin{proof}
If ${\rm ex}\,\widetilde{\mathsf{F}_R} = \widetilde{\mathsf{F}_R}$, or equivalently ${\rm ex}\,\widetilde{\mathsf{P}_R} = \widetilde{\mathsf{P}_R}$ (see, for instance \cite[Prop. 1.3]{lars-sergio-peder}), holds, then it follows from part (iv) $\Rightarrow$ (v) of \cite[Thm. 2.1]{lars-sergio-peder} that $R$ is left $\text{FP}_\infty$-regular. Now the claim follows from the previous theorem.
\end{proof}

\begin{corollary}
Over a left $\text{FP}_\infty$-regular ring, every weakly Ding injective (in the sense of \cite[Def. 3]{Iacob-wDI}) left $R$-module is absolutely clean.
\end{corollary}

\begin{proof}
Every weakly Ding injective left $R$-module $M$ is the cycle of an exact complex of FP-injective left $R$-modules $E_\bullet$ such that $\textrm{Hom}(F,E_\bullet)$ is exact for every FP-injective left $R$-module $F$. On the other hand, every exact complex of FP-injective left $R$-modules is an exact complex of absolutely clean left $R$-modules, so by Theorem \ref{theo:FPinfty-regular-characterization}, $E_\bullet$ is an $\rac$-complex, which in turn implies that $M$ is absolutely clean. \\
\end{proof}

\mbox{}

\begin{remark} ~\
\begin{enumerate}[(1)]
\item Let $R$ be a left $\text{FP}_\infty$-regular ring. Note that if in addition $R$ is left coherent (and so $R$ is left regular), the classes of weakly Ding injective and absolutely clean left $R$-modules coincide. This fact also follows from \cite[Thm. 4.3 (1) $\Leftrightarrow$ (9)]{GillespieIacob}. 

\item Moreover, if $R$ is left Noetherian, we recover the well-known fact that every Gorenstein injective left $R$-module is injective over a left regular ring.
\end{enumerate}
\end{remark}

The following result is a version of Theorem \ref{theo:FPinfty-regular-characterization} for modules of type $\text{FP}_n$.

\begin{proposition}\label{prop:FPn-regular-characterization}
Consider the following assertions for $n > 1$:
\begin{enumerate}[(a)]
\item $\mathsf{fd}(F) < \infty$ for every $F \in \fp_n$.

\item ${\rm ex}\,\widetilde{{}^{\top_1}\fp_n} = \widetilde{{}^{\top_1}\fp_n}$.

\item ${\rm ex}\,\widetilde{\fp_n^{\perp_1}} = \widetilde{\fp_n^{\perp_1}}$.

\item $\mathsf{pd}(F) < \infty$ for every $F \in \fp_n$.

\item ${\rm dw}\,\widetilde{{}^{\top_1}\fp_n} = {\rm dg}\,\widetilde{{}^{\top_1}\fp_n}$.

\item ${\rm dw}\,\widetilde{\fp_n^{\perp_1}} = {\rm dg}\,\widetilde{\fp_n^{\perp_1}}$.
\end{enumerate}
Then, (b) and (c) are equivalent, and the implications (b) $\Rightarrow$ (a), (c) $\Rightarrow$ (d), (b) $\Rightarrow$ (e) and (c) $\Rightarrow$ (f) hold. Moreover:
\begin{enumerate}[(1)]
\item If $R$ is left $n$-coherent, then the converse implications (b) $\Leftarrow$ (a), (c) $\Leftarrow$ (d), (b) $\Leftarrow$ (e) and (c) $\Leftarrow$ (f) also hold, and the six assertions are equivalent.

\item If (b) or (c) holds, then $R$ is left $n$-coherent, and the six assertions are true.
\end{enumerate}
\end{proposition}

\begin{proof}
The equivalence between (b) and (c) follows from the fact that $({}^{\top_1}\fp_n,\fp_n^{\perp_1})$ is a complete duality pair, and so applying \cite[Thm. 4.2.1 of the preprint version]{zhao-perez} yields two complete duality pairs $({\rm ex}\,\widetilde{{}^{\top_1}\fp_n},{\rm ex}\,\widetilde{\fp_n^{\perp_1}})$ and $(\widetilde{{}^{\top_1}\fp_n},\widetilde{\fp_n^{\perp_1}})$.

The implication (b) $\Rightarrow$ (a) follows as (d) $\Rightarrow$ (a) in the proof of Theorem \ref{theo:FPinfty-regular-characterization}, while (c) $\Rightarrow$ (d) is dual.

In order to show (b) $\Rightarrow$ (e), let $X_\bullet \in {\rm dw}\,\widetilde{{}^{\top_1}\fp_n}$. We prove that $\mathcal{H}{\rm om}(X_\bullet,V_\bullet)$ is an exact complex for every $V_\bullet \in \widetilde{({}^{\top_1}\fp_n)^{\perp_1}}$, where $\mathcal{H}{\rm om}(X_\bullet,V_\bullet)$ is the internal hom complex of abelian groups defined in \cite[p. 33]{juanramon}. Let us consider a short exact sequence $0 \to X_\bullet \to E_\bullet \to L_\bullet \to 0$ where $E_\bullet$ is exact and $L_\bullet$ is dg-projective (and so, in particular, in ${\rm dw}\,\widetilde{{}^{\top_1}\fp_n}$). Therefore, $E_\bullet \in {\rm ex}\,\widetilde{{}^{\top_1}\fp_n} = \,\widetilde{{}^{\top_1}\fp_n}$ by (b).  On the other hand, since $L_\bullet$ has projective components we get an exact sequence $0 \to \mathcal{H}{\rm om}(L_\bullet,V_\bullet) \to \mathcal{H}{\rm om}(E_\bullet,V_\bullet) \to \mathcal{H}{\rm om}(X_\bullet,V_\bullet) \to 0$, where $\mathcal{H}{\rm om}(L_\bullet,V_\bullet)$ is exact since $V_\bullet$ is an exact complex and $L_\bullet$ is dg-projective,  and $\mathcal{H}{\rm om}(E_\bullet,V_\bullet)$ is exact by \cite[Lem. 3.9]{gillespie}. Since the class of exact complexes satisfies the 2--out--of--3 property, we obtain that $\mathcal{H}{\rm om}(X_\bullet,V_\bullet)$ is exact for every $V_\bullet \in \widetilde{({}^{\top_1}\fp_n)^{\perp_1}}$, and hence $X_\bullet \in {\rm dg}\,\widetilde{{}^{\top_1}\fp_n}$. The implication (c) $\Rightarrow$ (f), on the other hand, follows by a similar argument.


If $R$ is left $n$-coherent, then converse implications (b) $\Leftarrow$ (a), (c) $\Leftarrow$ (d), (b) $\Leftarrow$ (e) and (c) $\Leftarrow$ (f) are a consequence of Theorem \ref{theo:FPinfty-regular-characterization}.

Finally, suppose that assertion (b) holds. Then, (e) holds since (b) $\Rightarrow$ (e). Thus, one can note the following equalities:
\[
\widetilde{{}^{\top_1}\fp_n} = {\rm ex}\,\widetilde{{}^{\top_1}\fp_n} = {\rm dw}\,\widetilde{{}^{\top_1}\fp_n} \cap \mathsf{Ex} = {\rm dg}\,\widetilde{{}^{\top_1}\fp_n} \cap \mathsf{Ex}
\]
where $\mathsf{Ex}$ denotes the class of exact complexes in $\Ch(\modr)$. The equality $\widetilde{{}^{\top_1}\fp_n} = {\rm dg}\,\widetilde{{}^{\top_1}\fp_n} \cap \mathsf{Ex}$ implies that $({}^{\top_1}\fp_n,({}^{\top_1}\fp_n)^{\perp_1})$ is hereditary, by \cite[Coroll. 3.13]{gillespie}. The latter, on the other hand, implies that $R$ is left $n$-coherent by \cite[Thm. 5.6]{bravo-perez}. \\ 
\end{proof}

\begin{remark} 
%
For $n = 0$ (resp., $n = 1$), if $R$ is left Noetherian (resp., left coherent) then the six assertions in Proposition \ref{prop:FPn-regular-characterization} are equivalent.
\end{remark}


\section{$n$\,-\,von Neumann regular rings}\label{sec:nvonNeumann}

Recall \cite[Def. 3.7]{zhu} that, for $n\geq 1$, a ring $R$ is called left $n$-regular if every left $R$-module of type $\text{FP}_n$ is projective. Since this is clearly equivalent to saying that every right $R$-module is in ${}^{\top_1}\fp_n$, to avoid confusion with the previous notion of left $\text{FP}_\infty$-regular ring, we choose to call them \emph{left $n$\,-\,von Neumann regular rings} (despite the lack of symmetry).

\begin{definition}\label{def-left-n-von}
Let $n \geq 1$, including possibly $n=\infty$. We say that a ring $R$ is \textbf{left $\bm{n}$-von Neumann regular} if every left $R$-module of type $\text{FP}_n$ is projective.
\end{definition}

Of course $n=1$ corresponds to the classical von Neumann regular rings.

Let us immediately point out the following two easy characterizations. These results extend \cite[Thm. 3.9]{zhu}.

\begin{proposition}\label{prop-left-n-von}
A ring $R$ is left $n$\,-\,von Neumann regular if and only if any of the following equivalent conditions holds:
\begin{enumerate}[(a)]
\item $\fp_n$ is precisely the class of all finitely generated projective left $R$-modules.

\item  $\varinjlim \fp_n = {}_R\mathsf{F}$. I.e., the direct limit closure of $\fp_n$ is  the class of all flat left $R$-modules.

\item Each right $R$-module is $\text{FP}_n$-flat. That is,  ${}^{\top_1}\fp_n = \modr$.

\item The Tor--pair generated by  $\fp_n$  is precisely $({}^{\top_1}\fp_n, \varinjlim \fp_n) =(\modr, {}_R\mathsf{F})$.

\item Every left $R$-module is $\text{FP}_n$-injective. That is, $\fp_n^{\perp_1}=\rmod$.

\item  The cotorsion pair cogenerated by  $\fp_n$ is precisely $({}_R\mathsf{P}, \rmod)$.
\end{enumerate}
\end{proposition}

\begin{proof}
Any finitely generated projective left $R$-module is of type $\text{FP}_n$  for each $n$.
Thus $R$ is $n$\,-\,von Neumann regular if and only if $\fp_n$ coincides with the class of all finitely generated projective left $R$-modules. So in this case,   the Govorov-Lazard Theorem implies that $\varinjlim \fp_n$, the direct limit closure of $\fp_n$, coincides with ${}_R\mathsf{F}$, the class of all flat left $R$-modules. It follows from our discussion in Section~\ref{sec:prelims} that $R$ is left $n$\,-\,von Neumann regular if and only if the Tor--pair generated by  $\fp_n$ satisfies $({}^{\top_1}\fp_n, \varinjlim \fp_n) =(\modr, {}_R\mathsf{F})$. Similarly, $R$ is left $n$\,-\,von Neumann regular if and only if the cotorsion pair cogenerated by  $\fp_n$ is exactly $({}_R\mathsf{P}, \rmod)$. It is easy to check that the remaining statements are equivalent. One uses that finitely presented flat modules are projective.
\end{proof}

We also have the following characterization of $n$\,-\,von Neumann regularity based on the $n$-coherence and the  global absolutely clean dimension of $R$. For the $n=\infty$ case, we consider every ring $R$ to be $\infty$-coherent, (because $\fp_{\infty}$ is always a thick class for any ring $R$).

\begin{proposition}\label{prop-left-n-von-Neuman-reg}
Let $n \geq 1$. A ring $R$ is left $n$\,-\,von Neumann regular if, and only if, $R$ is left $n$-coherent and  $\lacdim(R) =0$.
\end{proposition}

\begin{proof}
For the ``only if'' part, assume $R$ is left $n$\,-\,von Neumann regular. It follows from \cite[Thm. 5.6]{bravo-perez} that $R$ is left $n$-coherent (it is shown there for  $n>1$ and the $n=1$ case  is standard). Moreover, the same theorem asserts that the class of all level right $R$-modules coincides with ${}^{\top_1}\fp_n$. We conclude that all right $R$-modules are level. So by Theorem \ref{theorem-global-abs-lev-dim}, we have $\lacdim(R) = \rldim(R) = 0$.

Now for the ``if'' part, assume $R$ is left $n$-coherent and $\lacdim(R) = 0$. Then by Theorem \ref{theorem-global-abs-lev-dim}, we have $\rldim(R) = 0$. So every right $R$-module is level, and the left $n$-coherence of the ring implies that $\modr = {}^{\top_1}\fp_n$. Hence, $R$ is left $n$\,-\,von Neumann regular. \\
\end{proof}

\begin{example} From Proposition \ref{prop-left-n-von-Neuman-reg}, we can note the following examples of $n$\,-\,von Neumann regular rings:
\begin{enumerate}
\item The ring $R$ of Example \ref{example-inequal} is a 2-von Neumann regular ring, and hence $n$\,-\,von Neumann regular for all $n\geq2$.

\item Let $\varphi \colon R \to S$ be a faithfully flat homomorphism between commutative rings. If $S$ is  $n$\,-\,von Neumann regular, then so is $R$. Indeed, let $F \in \rmod$ be of type $\text{FP}_n$. By Example \ref{example-inequal3} (i), $\varphi_!(F)$ is of type $\text{FP}_n$ in ${}_S\mathsf{Mod}$, and so $\varphi_!(F)$ is projective. By \cite[Thm. 7.37]{trlifaj-book-vol1}, $F$ is projective. Hence, $R$ is $n$\,-\,von Neumann regular.

\item Let $$T = \left( \begin{array}{cc} A & 0 \\ U & B \end{array} \right)$$ be a triangular matrix ring as in Example \ref{example-inequal4} (so ${}_BU$ is projective and finitely generated, and $U_A$ is flat). If $T$ is $n$\,-\,von Neumann regular, then so are $A$ and $B$.

Firstly, note that for every left $A$-module $M_1$ and every left $B$-module $M_2$, we have the left $T$-modules $(M_1, U \otimes_A M_1)_{\rm id}$ and $(0,M_2)_0$. It then follows by Example \ref{example-inequal4} (ii) that $\lacdim(A) = \lacdim(B) = 0$. Regarding the $n$-coherence, if $M_1$ and $M_2$ are of type $\text{FP}_n$, we have by \cite[Prop. 1]{triangular-matrix} that so are $(M_1, U \otimes_A M_1)_{\rm id}$ and $(0,M_2)_0$. Since $T$ is left $n$-coherent, we have that these left $T$-modules are of type $\text{FP}_{n+1}$, and it is not hard to note that this in turn implies that $M_1$ and $M_2$ are of type $\text{FP}_{n+1}$. Hence, $A$ and $B$ are left $n$-coherent, and so $n$\,-\,von Neumann regular. \\
\end{enumerate}
\end{example}

\begin{corollary}
A ring $R$ is left $\infty$-von Neumann regular if, and only if, $\lacdim(R) = 0$. In particular, in this case $R$ is left self-absolutely clean (or equivalently, $(\rac,\rac^{\perp_1})$ is a perfect cotorsion pair).
\end{corollary}

\begin{proof}
Note that every ring is left $\infty$-coherent. Then, the first equivalence is a direct consequence of Proposition \ref{prop-left-n-von-Neuman-reg}. The equivalence in the second statement, on the other hand, follows from \cite[Thm. 4.4]{bravo-perez}.
\end{proof}

\begin{remark}
It is not true in general that if $R$ is left self-absolutely clean, then $R$ is left $\infty$-von Neumann regular. For instance, consider the (commutative) ring $R = \mathbb{Q}[x] / (x^2)$, which is self-injective (and so self-absolutely clean) but it is not von Neumann regular (= $\infty$-von Neumann regular in this case) since $x$ is a non-zero nilpotent element.
\end{remark}

\begin{definition}
Let $X_\bullet \in \Ch(\rmod)$ and $Y_\bullet \in \Ch(\modr)$. Then, we say that:
\begin{enumerate}[(1)]
\item $X_\bullet$ is \textbf{categorically $\bm{\text{FP}_n}$-pure} if the induced complex $\Hom_R(F,X_\bullet)$ of abelian groups is exact for every $F \in \fp_n$.

\item $Y_\bullet$ is \textbf{geometrically $\bm{\text{FP}_n}$-pure} if the induced complex $Y_\bullet \otimes_R F$ of abelian groups is exact for every $F \in \fp_n$. \\
\end{enumerate}
\end{definition}

\begin{corollary}\label{coro:nreg-and-purity}
The following assertions are equivalent for every $n\geq 1$:
\begin{enumerate}[(a)]
\item $R$ is left $n$\,-\,von Neumann regular.
\item Every chain complex of right $R$-modules is in ${\rm dg}\,\widetilde{{}^{\top_1}\fp_n}$.
\item Every exact complex of right $R$-modules is geometrically $\text{FP}_n$-pure.
\item Every chain complex of left $R$-modules is in ${\rm dg}\,\widetilde{\fp_n^{\perp_1}}$.
\item Every exact complex of left $R$-modules is categorically $\text{FP}_n$-pure.
\item $R$ is left $n$-coherent and $\lacdim(R) = 0$. \\
\end{enumerate}
\end{corollary}

\begin{proof} We already have the equivalence of (a) and (f) by Proposition~\ref{prop-left-n-von-Neuman-reg}.
\begin{itemize}
\item (a) $\Rightarrow$ (b): Since $\modr = {}^{\top_1}\fp_n$, note that \[{\rm dg}\,\widetilde{{}^{\top_1}\fp_n} = {\rm dg}\,\widetilde{\modr} = \Ch(\modr),\] since every chain map from any complex to any categorically injective complex is null-homotopic (as categorically injective complexes are contractible).

\item (b) $\Rightarrow$ (a): Let $M$ be any right $R$-module. Considering it to be a chain complex in the obvious way, it is in ${\rm dg}\,\widetilde{{}^{\top_1}\fp_n}$, by (b).  This in particular requires $M\in{}^{\top_1}\fp_n$, and so $\modr = {}^{\top_1}\fp_n$.

\item (a) $\Rightarrow$ (c): This is clear since every exact complex of right $R$-modules has cycles in ${}^{\top_1}\fp_n$, and so it is geometrically $\text{FP}_n$-pure.

\item (c) $\Rightarrow$ (a): Let $M$ be any right $R$-module. Since every short exact sequence ending in $M$ must be geometrically $\bm{\text{FP}_n}$-pure we again get $\modr = {}^{\top_1}\fp_n$.

\item (a) $\Leftrightarrow$ (d): Similar to (a) $\Leftrightarrow$ (b).

\item (a) $\Leftrightarrow$ (e): Similar to (a) $\Leftrightarrow$ (c).
\end{itemize}
\end{proof}


\section{The $\text{FP}_\infty$-singularity category of a ring}\label{sec-singularity}

In this section we give a generalization of the singularity category of a Noetherian ring, introduced by Buchweitz in \cite{Buchweitz}, and of the well-known fact that a Noetherian ring is regular if and only if its singularity category vanishes.

Before discussing the singularity category, let us right away state a proposition making a key observation. Recall that a chain complex of modules over any ring $R$ is called \emph{perfect} if it is quasi-isomorphic to a bounded complex of finitely generated projective $R$-modules. In particular, an $R$-module $M$ is \emph{perfect} if the complex $S^0(M)$ is perfect. Here, $S^0(M)$ denotes the complex with $M$ at degree zero, and $0$ elsewhere.

\begin{proposition}\label{prop-perfect-mod}
Let $R$ be a ring. A left $R$-module $F$ is perfect if, and only if, $F$ is of type $\textnormal{FP}_\infty$ and has  $\mathsf{fd}(F) = \mathsf{pd}(F) < \infty$.
\end{proposition}

\begin{proof}
Suppose that $F$ is of type $\textnormal{FP}_\infty$. By Lemma~\ref{lemma-pd-fd-FP} we have  $\mathsf{fd}(F) = \mathsf{pd}(F)$. If this number is finite, then clearly $F$ admits a finite  resolution
\[
0 \rightarrow P_n \xrightarrow{d_n} \cdots \rightarrow P_2 \xrightarrow{d_2} P_1 \xrightarrow{d_1} P_0 \xrightarrow{\epsilon} F \rightarrow 0
\]
by finitely generated projective modules. Then $S^0(F)$ is quasi-isomorphic to this resolution and hence perfect.

On the other hand, assume  $S^0(F)$  is quasi-isomorphic  to some bounded complex $P_\bullet$ of finitely generated projective modules. Then, $H_i(P_\bullet) = 0$ for all $i \neq 0$, and $F \cong H_0(P_\bullet) = Z_0(P_\bullet) / B_0(P_\bullet)$. Since $P_\bullet$ is bounded below, observe that $Z_i(P_\bullet)$ is a direct summand of $P_i$, for all $i \leq 0$. In particular, $Z_0(P_\bullet)$ must be a finitely generated projective module. Hence we have an exact complex
\[
0 \rightarrow P_n \xrightarrow{d_n} \cdots \rightarrow P_2 \xrightarrow{d_2} P_1 \xrightarrow{d'_1} Z_0(P_\bullet) \xrightarrow{} H_0(P_\bullet) \rightarrow 0.
\]
This is a finite resolution of $F \cong H_0(P_\bullet)$ by finitely generated projective modules. Therefore $F$ is both of type $\textnormal{FP}_{\infty}$ and of finite projective dimension.
\end{proof}

Now recall that $\mathcal{D}^{sg}(R)$, the \emph{singularity category} of a left Noetherian (resp. coherent) ring $R$,  is the Verdier quotient  of $\mathcal{D}^b({}_R\mathsf{mod})$, the bounded derived category of
 the abelian subcategory ${}_R\mathsf{mod}\subseteq \rmod$ of all finitely generated (resp. finitely presented) modules, by the thick subcategory determined by the perfect complexes. Of course ${}_R\mathsf{mod} = \fp_\infty$ when $R$ is left coherent (in particular when $R$ is left Noetherian).

Although $\fp_\infty\subseteq \rmod$ is no longer abelian when $R$ is not left coherent, it still has enough good properties to obtain the analogous quotient category for a general ring $R$. The full additive subcategory $\fp_\infty\subseteq \rmod$ is thick (see, for instance \cite[Prop. 2.3]{bravo-gillespie-hovey}), so in particular it is closed under extensions, and thus inherits a Quillen exact structure from the ambient abelian category $\rmod$. Moreover, $\fp_\infty$ being thick includes it being closed under direct summands,  and so it is idempotent complete.
The goal of this section therefore is to show that this is enough structure to define  the singularity category
 \[
 \sgf  := \dchf/\mathsf{Perf}^{\,b}(\fp_\infty),
 \]
 where $\dchf$ is the bounded derived category of all $R$-modules of type $\text{FP}_\infty$, and $\mathsf{Perf}^{\,b}(\fp_\infty)$ is the thick (triangulated) subcategory of all perfect complexes. Of course we will also show that $R$ is $\text{FP}_\infty$-regular if and only if the category $\sgf$ vanishes.


\subsection*{The bounded derived category of $\bm{\text{FP}_\infty}$-modules}

Now let $\fp_\infty \subseteq \rmod$ denote the additive full subcategory determined by the class of all left $R$-modules of type  $\text{FP}_\infty$, and let $\chf\subseteq \Ch(\rmod)$ be the corresponding additive category consisting of all bounded complexes of modules of type  $\text{FP}_\infty$. The objects of $\chf$ are the chain complexes of type $\text{FP}_\infty$, meaning they are precisely the objects of $\Ch(\rmod)$ admitting a projective resolution by finitely generated projective complexes \cite[Prop.~2.2]{bravo-gillespie-abs-clean-level-complexes}.

By identifying homotopic maps in $\chf$ we obtain $K^b(\fp_\infty)$, the \emph{bounded homotopy category of modules of type $\text{FP}_\infty$}. We let $[f]$ denote the equivalence class of all chain maps that are homotopic to $f\in\chf$. These are the morphisms in $K^b(\fp_\infty)$.  Since $K^b(\fp_\infty)$ is closed under suspensions, $\Sigma^n$, and under mapping cones, $C(f)$, it becomes a  triangulated category in the usual way. Indeed the standard construction of bounded homotopy categories and their triangulation   works for any additive category (such as $\fp_\infty$); see \cite[Ch. 3, Thm. 2.1.1]{dragan}.

We note that if $R$ is left coherent, then for any $F_\bullet \in K^b(\fp_\infty)$, the homology modules $H_n(F_\bullet)$ are again in $\fp_\infty$, for $\fp_1=\fp_\infty$ is abelian in this case. However, whenever $R$ is not left coherent there exist complexes $F_\bullet \in K^b(\fp_\infty)$ whose homology need not be of type $\text{FP}_\infty$. Nevertheless, we may still consider quasi-isomorphisms (i.e. homology isomorphisms), and we let $\class{S}^b$ denote the class of all quasi-isomorphisms in $K^b(\fp_\infty)$. For clarity, we emphasize that the complexes in $K^b(\fp_\infty)$ are strictly
bounded in the sense that all but finitely many terms are zero, not just that all but finitely many homology groups are zero. The same goes for the morphisms in $K^b(\fp_\infty)$ and $\class{S}^b$.

\begin{lemma}\label{lemma-bounded-der}
Let $K^b(\fp_\infty)$ be the bounded homotopy category of modules of type $\text{FP}_\infty$ and $\class{S}^b$ the class of all quasi-isomorphisms in $K^b(\fp_\infty)$. The following assertions hold:
\begin{enumerate}[(1)]
\item If $X_\bullet \in K^b(\fp_\infty)$ is acyclic, i.e. $H_n(X_\bullet) = 0$ for all $n \in \mathbb{Z}$, then $Z_n(X_\bullet) \in \fp_\infty$ for all $n\in\mathbb{Z}$. We also say that $X_\bullet$ is \textbf{exact}, for it is an exact complex relative to the exact structure that $\fp_\infty$ inherits from $\rmod$. I.e., it is obtained by splicing together short exact sequences having all three terms in $\fp_\infty$.

\item A chain map $f \colon X_\bullet \xrightarrow{} Y_\bullet$ is in $\class{S}^b$ if, and only if, its mapping cone, $C(f)$,  is exact in the above sense.

\item $\class{S}^b$  is a localizing class and is compatible with the triangulation on $K^b(\fp_\infty)$. It is also locally small in the sense of \cite[10.3.6]{weibel}.
\end{enumerate}
Consequently,  the \textbf{bounded derived category of modules of type $\bm{\text{FP}_\infty}$}, denoted by $\dchf$, exists. It is the localization of $K^b(\fp_\infty)$ with respect to $\class{S}^b$ and as such it satisfies the following universal property:
\begin{enumerate}[(1)]
\setcounter{enumi}{3}
\item There is a triangulated functor $Q \colon K^b(\fp_\infty)\xrightarrow{}\dchf$ that takes all morphisms of $\class{S}^b$ to isomorphisms and $Q$ is universally initial with respect to this property. That is, for any other triangulated category $\class{T}$ and triangulated functor $F \colon K^b(\fp_\infty)\xrightarrow{} \class{T}$ taking all  morphisms of $\class{S}^b$ to isomorphisms, there exists a unique (and triangulated) functor $\bar{F} \colon \dchf\xrightarrow{} \class{T}$ such that $F=\bar{F}\circ Q$.
\end{enumerate}
\end{lemma}

\begin{proof}
These are all easy or standard facts. Statement (1) follows from the facts that $X_\bullet$ is bounded and that $\fp_\infty$ satisfies the 2--out--of--3 property on short exact sequences. Statement (2) is the usual   standard result: A chain map $f$ between $R$-complexes is a quasi-isomorphism if, and only if, its cone $C(f)$ is acyclic. Although the  homology modules need not be of type $\text{FP}_\infty$, this is not required for the argument. For example, the argument in \cite[Ch.~3, Lem.~3.1.1]{dragan} still holds simply because the homology modules do exist in the ambient abelian category of $R$-modules. Next, a detailed proof of statement (3) can be found in \cite[Ch. 3, Prop. 3.1.2]{dragan}. Again, the proof works in the exact same way despite the author working in an abelian category. The ambient abelian category of $R$-modules allows for us to speak of homology modules and quasi-isomorphisms.
Now, since up to isomorphism there is just a set of bounded complexes of modules of type $\text{FP}_\infty$, the class $\class{S}^b$ is certainly locally small in the sense of \cite[\S\,10.3.6]{weibel}. This means the localization category $\dchf := K^b(\fp_\infty)[\class{S}^{b\ -1}]$ exists \cite[\S\,10.3.7]{weibel}. Finally, statement (4) follows from the fundamental result about localizations, see \cite[Ch. 2, Thm. 1.6.2]{dragan}.
\end{proof}

By definition, a morphism  in $\dchf$ is an equivalence class of left roofs, (or equivalently one could use right roofs instead). Thus a morphism $X_\bullet \xrightarrow{} Y_\bullet$   in $\dchf$ is represented by a \emph{left roof}, which is a diagram
\[
\begin{tikzcd}
& X'_\bullet \arrow[dl, "{[s]}"', "\simeq"] \arrow[dr, "{[f]}"] & \\
X_\bullet & & Y_\bullet
\end{tikzcd}
\]
 of morphisms in $K^b(\fp_\infty)$, where the symbol $\simeq$ denotes that $s \in \class{S}^b$ (so $s$ is a quasi-isomorphism, that is, has $C(s)$ exact). See \cite[Ch. 1]{dragan} for details.


\subsection*{The thick subcategory of perfect complexes}
Now let ${}_R\mathsf{proj}\subseteq \fp_\infty$ denote the full subcategory consisting of all finitely generated projective (left) $R$-modules, and let $K^b({}_R\mathsf{proj})\subseteq K^b(\fp_\infty)$ be the corresponding full subcategory determined by all bounded complexes of modules in ${}_R\mathsf{proj}$.

\begin{lemma}\label{lemma-quasi-perf}
Let $P_\bullet \in K^b({}_R\mathsf{proj})$ and $s \colon X_\bullet \xrightarrow{} P_\bullet$ be in $\class{S}^b$, so $s$ is a quasi-isomorphism. Then there is a quasi-isomorphism $t \colon P_\bullet \xrightarrow{} X_\bullet$ such that $[st] = [1_P]$.
\end{lemma}

\begin{proof}
Write a distinguished triangle $X_\bullet \xrightarrow{[s]} P_\bullet \xrightarrow{} C(s) \xrightarrow{} \Sigma X_\bullet$ in $K^b(\fp_\infty)$. We have $C(s)$ is exact and therefore any  chain map $P_\bullet \xrightarrow{} C(s)$ is null homotopic. So applying the Hom functor  $K^b(\fp_\infty)(P_\bullet, -) \colon K^b(\fp_\infty) \xrightarrow{} \textbf{Ab}$ to the above distinguished triangle yields an exact sequence of abelian groups with
\[
K^b(\fp_\infty)(P_\bullet, C(s))=0.
\]
This implies $[s]_* := \Hom_{K^b}(P_\bullet, [s])$ is an epimorphism. In particular there is a chain map $t \colon P_\bullet \xrightarrow{} X_\bullet$ such that $[1_{P_\bullet}]=[s]_*([t]) =[st]$. Note that $t$ must also be a quasi-isomorphism.
\end{proof}

\begin{lemma}\label{lemma-fullyfaithful}
The restriction of the canonical functor $Q \colon K^b(\fp_\infty)\xrightarrow{}\dchf$ to the full subcategory $K^b({}_R\mathsf{proj})\subseteq K^b(\fp_\infty)$ determines a fully faithful functor.
\end{lemma}

\begin{proof}
We first prove that $Q$ is faithful when restricted to $K^b({}_R\mathsf{proj})$. So let $f$ and $g$ be any two chain maps representing parallel morphisms $P_\bullet \xrightarrow{} Y_\bullet$ in $K^b({}_R\mathsf{proj})$, and assume $Q([f]) = Q([g])$ in $\dchf$. By the very definitions of the functor $Q$, and equivalence of left roofs, this means we have a commutative diagram in $K^b(\fp_\infty)$
\[
\begin{tikzcd}
& P_\bullet \arrow[dl, "{[1_{P_\bullet}]}"'] \arrow[dr, "{[f]}"] & \\
P_\bullet & W_\bullet \arrow[u, "{[s]}"'] \arrow[d, "{[s]}"'] & Y_\bullet \\
& P_\bullet \arrow[ul, "{[1_{P_\bullet}]}"] \arrow[ur, "{[g]}"'] & \\
\end{tikzcd}
\]
with $s\in\class{S}^b$ and with $[fs] = [gs]$, i.e., $fs$ homotopic to $gs$.
By Lemma~\ref{lemma-quasi-perf}, there is a chain map $t \colon P_\bullet \xrightarrow{} W_\bullet$ such that $[st] = [1_{P_\bullet}]$. So then
\[
[fs] = [gs] \implies [fst] = [gst] \implies [f] = [g],
\]
proving that the functor $Q$ is faithful.

Next we prove that the restriction of $Q$ to $K^b({}_R\mathsf{proj})$ is a full functor. So let the left roof
\[
\begin{tikzcd}
& Z_\bullet \arrow[dl, "{[s]}"', "\simeq"] \arrow[dr, "{[f]}"] & \\
P_\bullet & & Y_\bullet
\end{tikzcd}
\]
be a representative of some morphism in $\dchf$ between two bounded complexes $P_\bullet$, $Y_\bullet$ of finitely generated projective modules. By Lemma \ref{lemma-quasi-perf} there exists a $t \colon P_\bullet \xrightarrow{} Z_\bullet$ such that $[st] = [1_P]$.
Therefore we have a commutative diagram in  $K^b(\fp_\infty)$
\[
\begin{tikzcd}
& Z_\bullet \arrow[dl, "{[s]}"', "\simeq"] \arrow[dr, "{[f]}"] & \\
P_\bullet & P_\bullet \arrow[u, "{[t]}"'] \arrow[d, "{[1_{P_\bullet}]}"] & Y_\bullet \\
& P_\bullet \arrow[ul, "{[1_P]}", "\simeq"'] \arrow[ur, "{[ft]}"'] & \\
\end{tikzcd}
\]
This means exactly that the originally given left roof is equivalent to the left roof
\[
Q([ft]) := P_\bullet \xleftarrow{[1_P]} P_\bullet \xrightarrow{[ft]} Y_\bullet.
\]
So the restriction of $Q$ to $K^b({}_R\mathsf{proj})$ is full. \\
\end{proof}

\begin{definition}\label{def:perfect_complex}
A bounded chain complex $X_\bullet$ of modules of type $\text{FP}_\infty$ is \textbf{perfect} if it is in the essential image of the restriction of $Q$ to $K^b({}_R\mathsf{proj})$, that is,  the composite
\[
K^b({}_R\mathsf{proj}) \xrightarrow{\subseteq} K^b(\fp_\infty)\xrightarrow{Q}\dchf.
\]
In other words, $X_\bullet$ is perfect if it is isomorphic in $\dchf$ to some bounded complex of finitely generated projective modules. We let $\mathsf{Perf}^{\,b}(\fp_\infty)$ denote the full subcategory of all perfect complexes in $\dchf$.
\end{definition}


\begin{proposition}\label{prop-perf-thick}
$\mathsf{Perf}^{\,b}(\fp_\infty)$ is a thick triangulated subcategory of $\dchf$. A bounded complex $X_\bullet$ of modules of type $\textnormal{FP}_{\infty}$ is in $\mathsf{Perf}^{\,b}(\fp_\infty)$ if, and only if, there exists a quasi-isomorphism $f \colon P_\bullet \xrightarrow{} X_\bullet$  where $P_\bullet$ is a bounded complex of finitely generated projective modules.
\end{proposition}

\begin{proof}
Let us first prove the stated characterization of the complexes in $\mathsf{Perf}^{\,b}(\fp_\infty)$.
We note that any isomorphism  $X_\bullet \cong P_\bullet$ in $\dchf$, with $P_\bullet$ a bounded complex of finitely generated projective modules, can be represented by a left roof
\[
X_\bullet \xleftarrow{[s']} X'_\bullet \xrightarrow{[s]} P_\bullet
\]
where $s, s' \in\class{S}^b$. By Lemma \ref{lemma-quasi-perf} there is a quasi-isomorphism $t \colon P_\bullet \xrightarrow{} X'_\bullet$. So then $s't \colon P_\bullet \xrightarrow{} X_\bullet$ is a quasi-isomorphism. On the other hand, if $f \colon P_\bullet \xrightarrow{} X_\bullet$ is a quasi-isomorphism, then $Q([f])$ is an isomorphism in $\dchf$, by Lemma \ref{lemma-bounded-der} (4).

Now we use this characterization to show $\mathsf{Perf}^{\,b}(\fp_\infty)$ is a thick subcategory of $\dchf$. First, $\mathsf{Perf}^{\,b}(\fp_\infty)$  is closed under $\Sigma^n$ (i.e. suspensions) because  $f \colon P_\bullet \xrightarrow{} X_\bullet$ is a quasi-isomorphism  with $P_\bullet \in K^b({}_R\mathsf{proj})$ if and only if  $\Sigma f \colon \Sigma P_\bullet \xrightarrow{} \Sigma X_\bullet$ is a quasi-isomorphism with $\Sigma P_\bullet \in K^b({}_R\mathsf{proj})$. Second, assume $X_\bullet, Y_\bullet \in \dchf$ are perfect and write quasi-isomorphisms $f \colon P_\bullet \xrightarrow{} X_\bullet$  and $g \colon Q_\bullet \xrightarrow{} Y_\bullet$ with $P_\bullet, Q_\bullet \in K^b({}_R\mathsf{proj})$. Then $f\oplus g \colon P_\bullet \oplus Q_\bullet \xrightarrow{} X_\bullet \oplus Y_\bullet$ is again a quasi-isomorphism, and $P_\bullet \oplus Q_\bullet \in K^b({}_R\mathsf{proj})$. Since $X_\bullet \oplus Y_\bullet$ is indeed the biproduct of $X_\bullet$ and $Y_\bullet$ in $\dchf$, this means $\mathsf{Perf}^{\,b}(\fp_\infty)$ is closed under biproducts.

More generally, let $X_\bullet \xrightarrow{} Y_\bullet$ be a morphism in $\dchf$ with $X_\bullet, Y_\bullet \in \mathsf{Perf}^{\,b}(\fp_\infty)$. We are to show that its cone is  also in $\mathsf{Perf}^{\,b}(\fp_\infty)$. Let $f \colon P_\bullet \xrightarrow{} X_\bullet$  and $g \colon P'_\bullet \xrightarrow{} Y_\bullet$ be quasi-isomorphisms with $P_\bullet, P'_\bullet \in K^b({}_R\mathsf{proj})$. We may take the cone on $X_\bullet \xrightarrow{} Y_\bullet$  in $\dchf$ to obtain the solid arrows of the diagram in $\dchf$ shown:
 \[
\begin{tikzcd}
P_\bullet \arrow[d, "Q({[f]})"', "\cong"] \arrow[r, "Q({[h]})" , dashed] & P'_\bullet \arrow[d, "Q({[g]})", "\cong"'] \arrow[r, dashed]  & C(h) \arrow[r, dashed] \arrow[d, dashed]  & \Sigma P_\bullet  \arrow[d, "\cong"] \\
X_\bullet \arrow[r] & Y_\bullet \arrow[r] & C_\bullet \arrow[r] & \Sigma X_\bullet
\end{tikzcd}
\]
Since $Q([f])$ and $Q([g])$ are isomorphisms the dashed arrow $P_\bullet \xrightarrow{} P'_\bullet$ uniquely exists so that the left square commutes. It being a map between bounded complexes of finitely generated projective modules, the fullness of the functor in Lemma \ref{lemma-fullyfaithful} shows that $P_\bullet \xrightarrow{} P'_\bullet$ equals $Q([h])$ for some chain map $h \colon P_\bullet \xrightarrow{} P'_\bullet$.  The cone on $h$, denoted $C(h)$, is clearly in $K^b({}_R\mathsf{proj})$ since $P_\bullet, P'_\bullet \in K^b({}_R\mathsf{proj})$. The top triangle with dashed arrows is the image under $Q$ of a distinguished triangle in $K^b(\fp_\infty)$, and hence is a distinguished triangle in $\dchf$.  Thus, we get the dashed arrow $C(h) \xrightarrow{} C_\bullet$ providing commutative squares  in $\dchf$, and by the Five Lemma it must be an isomorphism. This proves $C_\bullet$ is a perfect complex in $\dchf$.

Finally, we argue that $\mathsf{Perf}^{\,b}(\fp_\infty)$ is closed under direct summands in $\dchf$.  Let $X_\bullet = A_\bullet \oplus B_\bullet$ be a coproduct in $\dchf$ and assume $X_\bullet \in \mathsf{Perf}^{\,b}(\fp_\infty)$. Since $X_\bullet$ is isomorphic to a bounded complex $P_\bullet$ of finitely generated projective modules, this data implies the existence of morphisms $f \colon A_\bullet \xrightarrow{} P_\bullet$ and $r \colon P_\bullet \xrightarrow{} A_\bullet$ in $\dchf$ such that  $rf = 1_{A_\bullet}$.  Let $e := fr$. Then $e^2 = e \colon P_\bullet \xrightarrow{} P_\bullet$ is a (split) idempotent in $\dchf$. By the fullness of the functor $Q$ of Lemma \ref{lemma-fullyfaithful} we know $e = Q[g]$ for some chain map $g \colon P_\bullet \xrightarrow{} P_\bullet$. Then we get $Q([g]^2) = Q[g]$ and by the faithfulness of the functor in Lemma~\ref{lemma-fullyfaithful} we get that $[g]^2 = [g]$. That is, $[g]$ is an idempotent in $K^b({}_R\mathsf{proj})$. It is non-trivial but well-known that $K^b({}_R\mathsf{proj})$ is idempotent complete; for example, see \cite[Prop. 3.4]{neeman-idempotent}. In particular, the idempotent $[g]$ must split, meaning there must be chain maps $i \colon Q_\bullet \xrightarrow{} P_\bullet$ and $p \colon P_\bullet \xrightarrow{} Q_\bullet$ with  $Q_\bullet \in K^b({}_R\mathsf{proj})$ such that $[g] = [i][p]$ and $[1_{Q_\bullet}] = [p][i]$. Then $Q[g] = Q[i] Q[p]$ is another splitting of the idempotent $e = Q[g]$. But it is straightforward to check that idempotent splittings are unique up to a unique isomorphism. In the current situation, this presents as $Q[p]\circ f \colon A_\bullet \xrightarrow{} Q_\bullet$ being an isomorphism in $\dchf$ with inverse $r\circ Q[i] \colon Q_\bullet \xrightarrow{} A_\bullet$.  This shows $A_\bullet \in \mathsf{Perf}^{\,b}(\fp_\infty)$.
\end{proof}

\begin{remark}\label{rmk:prop-characterize-fp}
Proposition \ref{prop-perfect-mod} uses the standard definition that a perfect complex is one that is isomorphic in $\mathcal{D}(R)$ to a bounded complex of finitely generated projective modules, while our Definition \ref{def:perfect_complex} states being isomorphic in $\dchf$ to such a complex. The two notions agree for complexes $X_\bullet \in K^b(\fp_\infty)$. Indeed, an isomorphism $P_\bullet \simeq X_\bullet$ in $\mathcal{D}(R)$ with $P_\bullet \in K^b({}_R\mathsf{proj})$ is represented by an actual quasi-isomorphism $P_\bullet \to X_\bullet$, since $P_\bullet$ is $K$-projective, and Proposition \ref{prop-perf-thick} then gives $X_\bullet \in \mathsf{Perf}^{\,b}(\fp_\infty)$. Conversely, Proposition \ref{prop-perf-thick} gives a quasi-isomorphism $P_\bullet \to X_\bullet$ with $P_\bullet \in K^b({}_R\mathsf{proj})$.
\end{remark}


\subsection*{The singularity category and $\bm{\text{FP}_\infty}$-regularity}

We now define the generalized singularity category and use it to characterize $\text{FP}_\infty$-regular rings.

\begin{definition}
Define the (\textbf{left}) $\textbf{FP}_{\bm{\infty}}$\textbf{-singularity category of a ring $\bm{R}$} to be the Verdier quotient: $$\sgf := \dchf/\mathsf{Perf}^{\,b}(\fp_\infty)$$  where $\fp_\infty\subseteq\rmod$  is the fully exact subcategory of all (left) $R$-modules of type $\text{FP}_\infty$. \\
\end{definition}

The following result is a continuation of Theorem \ref{theo:FPinfty-regular-characterization}. \\

\begin{theorem}[Further characterizations of $\text{FP}_\infty$-regular rings]\label{prop-characterize-fp}
The following assertions are equivalent for a ring $R$:
\begin{enumerate}[(a)]
\item[(a)] $R$ is left $\text{FP}_\infty$-regular.

\item[(h)] A  left $R$-module $F$ is perfect if and only if $F$ is of type $\textnormal{FP}_{\infty}$.

\item[(i)] Every bounded chain complex of left $R$-modules of type $\text{FP}_\infty$ is  perfect. 

\item[(j)] The left $\text{FP}_\infty$-singularity category, $\sgf$,   is trivial.
\end{enumerate}
\end{theorem}

\begin{proof}
First note that (a) and (h) are equivalent by Proposition \ref{prop-perfect-mod} and Remark \ref{rmk:prop-characterize-fp}.
\begin{itemize}
\item (h) $\Rightarrow$ (i): By the hypothesis (h), any complex of the form $S^n(F)$, where $F$ is a module of type $\textnormal{FP}_{\infty}$, is a perfect complex. Now note that each bounded chain complex of modules of type $\text{FP}_\infty$ is inductively built up from a finite number of extensions of such complexes of the form $S^n(F)$. At each step, the extension is a short exact sequence, and thus induces a triangle in the derived category, $\dchf$.  By induction,  two of the three complexes in the triangle are perfect, so the third one must also be perfect since the perfect complexes form a triangulated subcategory of $\dchf$ by Proposition~\ref{prop-perf-thick}.

\item (i) $\Rightarrow$ (h): This is trivial.  
\end{itemize}
Finally we comment as to why (i) and (j) are equivalent.  Since $\mathsf{Perf}^{\,b}(\fp_\infty)$ is a thick subcategory of $\dchf$,  a fundamental property of Verdier localization says that the zero objects of  $\sgf$ are precisely the complexes in $\mathsf{Perf}^{\,b}(\fp_\infty)$.
So by the equivalence of (a) and (i),  $\sgf = 0$ if, and only if, $R$ is a left $\text{FP}_\infty$-regular ring.
\end{proof}


\section*{Declaration of AI usage}

All mathematical content in this paper was conceived and developed exclusively by the authors. Upon completing a near-final draft, the authors used ChatGPT (version 6.2) and Claude (version Opus 5.5) to identify arguments requiring clarification, potentially overlooked citations, and grammatical or typographical errors. Only minor revisions were made based on this feedback. The authors take full responsibility for the content of the manuscript.


\section*{Acknowledgements}

Part of this research was carried out while the third author was visiting Sergio Estrada at the Department of Mathematics of the University of Murcia in June of 2025 and November of 2026. He thanks UM faculty and staff for their hospitality and kindness. Discussions on this paper also took place while the first author was visiting James Gillespie at Ramapo College in March 2026. He is grateful for the warm hospitality and the excellent working conditions provided during his stay.


\section*{Funding}

The first author was supported by grant 22004/PI/22 funded by Fundaci\'on S\'eneca, Agencia de Ciencia y Tecnolog\'ia de la Regi\'on de Murcia. The first and third authors were also supported by grant PID2024-155576NB-I00 funded by MICIU/AEI/10.13039/501100011033 /FEDER, UE.

The third author was supported by the following institutions and grants: ANII - Agencia Nacional de Investigaci\'on e Innovaci\'on, and PEDECIBA - Programa de Desarrollo de las Ciencias B\'asicas.



\bibliographystyle{alpha}
\bibliography{biblio_nreg}

\begin{thebibliography}{\v{S}14}

\bibitem[AB56]{AB56}
M.~Auslander and D.~A. Buchsbaum.
\newblock Homological dimension in {N}oetherian rings.
\newblock {\em Proc. Nat. Acad. Sci. U.S.A.}, 42:36--38, 1956.

\bibitem[AB57]{AB57}
M.~Auslander and D.~A. Buchsbaum.
\newblock Homological dimension in local rings.
\newblock {\em Trans. Amer. Math. Soc.}, 85:390--405, 1957.

\bibitem[Ber71]{bertin-coherent-regular}
J.~Bertin.
\newblock Anneaux coh\'erents r\'eguliers.
\newblock {\em C. R. Acad. Sci. Paris S\'er. A-B}, 273:A590--A591, 1971.

\bibitem[Ber72]{Ber72}
J.~Bertin.
\newblock Anneaux coh\'erents de dimension homologique finie.
\newblock In {\em Colloque d'{A}lg\`ebre {C}ommutative ({R}ennes, 1972)}, pages
  Exp. No. 16, 12. Univ. Rennes, Rennes, 1972.

\bibitem[BG16]{bravo-gillespie-abs-clean-level-complexes}
D.~Bravo and J.~Gillespie.
\newblock Absolutely clean, level, and {G}orenstein {AC}-injective complexes.
\newblock {\em Comm. Algebra}, 44(5):2213--2233, 2016.

\bibitem[BGH14]{bravo-gillespie-hovey}
D.~Bravo, J.~Gillespie, and M.~Hovey.
\newblock The stable module category of a general ring.
\newblock {\em Preprint. arXiv:1405.5768}, 2014.

\bibitem[BHS64]{BassHellerSwan64}
H.~Bass, A.~Heller, and R.~G. Swan.
\newblock The {W}hitehead group of a polynomial extension.
\newblock {\em Inst. Hautes \'Etudes Sci. Publ. Math.}, (22):61--79, 1964.

\bibitem[BM67]{BassMurthy67}
H.~Bass and M.~P. Murthy.
\newblock Grothendieck groups and {P}icard groups of abelian group rings.
\newblock {\em Ann. of Math. (2)}, 86:16--73, 1967.

\bibitem[BN93]{neeman-idempotent}
M.~B\"okstedt and A.~Neeman.
\newblock Homotopy limits in triangulated categories.
\newblock {\em Compositio Math.}, 86(2):209--234, 1993.

\bibitem[Bou98]{Bourbaki}
N.~Bourbaki.
\newblock {\em Commutative algebra. {C}hapters 1--7}.
\newblock Elements of Mathematics (Berlin). Springer-Verlag, Berlin, 1998.
\newblock Translated from the French, Reprint of the 1989 English translation.

\bibitem[BP17]{bravo-perez}
D.~Bravo and M.~A. P\'{e}rez.
\newblock Finiteness conditions and cotorsion pairs.
\newblock {\em J. Pure Appl. Algebra}, 221(6):1249--1267, 2017.

\bibitem[BP19]{bravo-parra}
D.~Bravo and C.~E. Parra.
\newblock Torsion pairs over {{\(n\)}}-hereditary rings.
\newblock {\em Commun. Algebra}, 47(5):1892--1907, 2019.

\bibitem[Buc86]{Buchweitz}
R.-O. Buchweitz.
\newblock {Maximal Cohen-Macaulay Modules and Tate-Cohomology Over Gorenstein
  Rings}.
\newblock 1986.

\bibitem[CET26]{lars-sergio-peder}
L.~W. Christensen, S.~Estrada, and P.~Thompson.
\newblock Acyclic {C}omplexes and {R}egular {R}ings.
\newblock {\em Mediterr. J. Math.}, 23(2):Paper No. 57, 2026.

\bibitem[Cos94]{Costa94}
D.~L. Costa.
\newblock Parameterizing families of non-{Noetherian} rings.
\newblock {\em Commun. Algebra}, 22(10):3997--4011, 1994.

\bibitem[DL23]{triangular-matrix}
A.-M. Daiqing and B.~Lu.
\newblock {$(n,d)$-Injective modules over triangular matrix rings}.
\newblock {\em Journal of Shandong University (Natural Science)},
  58(2):105--110, 2023.

\bibitem[EJ00]{enochs-jenda-book}
E.~E. Enochs and O.~M.~G. Jenda.
\newblock {\em Relative homological algebra}, volume~30 of {\em De Gruyter
  Expositions in Mathematics}.
\newblock Walter de Gruyter \& Co., Berlin, 2000.

\bibitem[ET01]{ET01}
P.~C. Eklof and J.~Trlifaj.
\newblock How to make {E}xt vanish.
\newblock {\em Bull. London Math. Soc.}, 33(1):41--51, 2001.

\bibitem[GI]{GillespieIacob}
J.~Gillespie and A.~Iacob.
\newblock Homological dimensions of complexes over coherent regular rings.
\newblock {\em Kyoto J. Math. (In press).}

\bibitem[Gil04]{gillespie}
J.~Gillespie.
\newblock The flat model structure on {${\rm Ch}(R)$}.
\newblock {\em Trans. Amer. Math. Soc.}, 356(8):3369--3390, 2004.

\bibitem[Gil08]{gillespie-degreewise-model-strucs}
J.~Gillespie.
\newblock Cotorsion pairs and degreewise homological model structures.
\newblock {\em Homology Homotopy Appl.}, 10(1):283--304, 2008.

\bibitem[Gil17a]{gillespie-models-for-hocats-of-injectives}
J.~Gillespie.
\newblock Models for homotopy categories of injectives and {G}orenstein
  injectives.
\newblock {\em Comm. Algebra}, 45(6):2520--2545, 2017.

\bibitem[Gil17b]{gillespie-frontiers-china}
J.~Gillespie.
\newblock On the homotopy category of {AC}-injective complexes.
\newblock {\em Front. Math. China}, 12(1):97--115, 2017.

\bibitem[Gil19]{gillespie-AC-Gorenstein-stable}
J.~Gillespie.
\newblock A{C}-{G}orenstein rings and their stable module categories.
\newblock {\em J. Aust. Math. Soc.}, 107(2):181--198, 2019.

\bibitem[Gla89]{glaz}
S.~Glaz.
\newblock {\em Commutative coherent rings}, volume 1371 of {\em Lecture Notes
  in Mathematics}.
\newblock Springer-Verlag, Berlin, 1989.

\bibitem[GR99]{juanramon}
J.~R. Garc\'ia~Rozas.
\newblock {\em Covers and envelopes in the category of complexes of modules},
  volume 407 of {\em Chapman \& Hall/CRC Research Notes in Mathematics}.
\newblock Chapman \& Hall/CRC, Boca Raton, FL, 1999.

\bibitem[Gro64]{grothendieck}
A.~Grothendieck.
\newblock \'el\'ements de g\'eom\'etrie alg\'ebrique. {IV}. \'etude locale des
  sch\'emas et des morphismes de sch\'emas. {I}.
\newblock {\em Inst. Hautes \'Etudes Sci. Publ. Math.}, (20):259, 1964.

\bibitem[GT12]{trlifaj-book-vol1}
R.~G\"obel and J.~Trlifaj.
\newblock {\em Approximations and endomorphism algebras of modules. {V}olume
  1}, volume~41 of {\em De Gruyter Expositions in Mathematics}.
\newblock Walter de Gruyter GmbH \& Co. KG, Berlin, extended edition, 2012.
\newblock Approximations.

\bibitem[GW04]{GoodearlWarfield04}
K.~R. Goodearl and R.~B. Warfield.
\newblock {\em An introduction to noncommutative {Noetherian} rings}, volume~61
  of {\em Lond. Math. Soc. Stud. Texts}.
\newblock Cambridge: Cambridge University Press, 2nd edition, 2004.

\bibitem[HJ09]{HJ09}
H.~{Holm} and P.~{J{\o}rgensen}.
\newblock {Cotorsion pairs induced by duality pairs}.
\newblock {\em {J. Commut. Algebra}}, 1(4):621--633, 2009.

\bibitem[HV00]{HaghanyVaradarajan00}
A.~Haghany and K.~Varadarajan.
\newblock Study of modules over formal triangular matrix rings.
\newblock {\em J. Pure Appl. Algebra}, 147(1):41--58, 2000.

\bibitem[Iac25]{Iacob-wDI}
A.~Iacob.
\newblock Weakly {Ding} injective preenvelopes and covers.
\newblock {\em Commun. Algebra}, 53(10):4487--4497, 2025.

\bibitem[II09]{IacobIyengar}
A.~Iacob and S.~B. Iyengar.
\newblock Homological dimensions and regular rings.
\newblock {\em J. Algebra}, 322(10):3451--3458, 2009.

\bibitem[KM04]{kabbaj-mahdou}
S.-E. Kabbaj and N.~Mahdou.
\newblock Trivial extensions defined by coherent-like conditions.
\newblock {\em Commun. Algebra}, 32(10):3937--3953, 2004.

\bibitem[Kru38]{Kru38}
W.~Krull.
\newblock Dimensionstheorie in {S}tellenringen.
\newblock {\em J. Reine Angew. Math.}, 179:204--226, 1938.

\bibitem[Lam99]{lam}
T.~Y. Lam.
\newblock {\em Lectures on modules and rings}, volume 189 of {\em Graduate
  Texts in Mathematics}.
\newblock Springer-Verlag, New York, 1999.

\bibitem[Mao20]{Mao20}
L.~X. Mao.
\newblock Cotorsion pairs and approximation classes over formal triangular
  matrix rings.
\newblock {\em J. Pure Appl. Algebra}, 224(6):21, 2020.
\newblock Id/No 106271.

\bibitem[Mil]{dragan}
D.~Mil\v{i}ci\'{c}.
\newblock {Lectures on Derived Categories. Available online at:} \\
  \href{https://www.math.utah.edu/~milicic/Eprints/dercat.pdf}{https://www.math.utah.edu/$\sim$milicic/Eprints/dercat.pdf}.

\bibitem[Par26]{Par25}
R.~Parra.
\newblock {Regularity and $K_0$-Regularity under Finiteness Conditions}.
\newblock {\em Preprint. arXiv:2509.05109v2}, 2026.

\bibitem[Rot09]{rotman}
J.~J. Rotman.
\newblock {\em An introduction to homological algebra}.
\newblock Universitext. Springer, New York, second edition, 2009.

\bibitem[Ser56]{Ser56}
J.-P. Serre.
\newblock Sur la dimension homologique des anneaux et des modules
  noeth\'eriens.
\newblock In {\em Proceedings of the international symposium on algebraic
  number theory, {T}okyo \& {N}ikko, 1955}, pages 175--189. Science Council of
  Japan, Tokyo, 1956.

\bibitem[Sha26]{shaul}
L.~Shaul.
\newblock K-injective complexes in commutative algebra.
\newblock {\em Preprint. arXiv:2610.05884v1}, 2026.

\bibitem[Ste70]{stenstrom-fp}
B.~Stenstr\"om.
\newblock Coherent rings and {FP}-injective modules.
\newblock {\em J. London Math. Soc. (2)}, 2:323--329, 1970.

\bibitem[\v{S}14]{stovicek}
J.~\v{S}\v{t}ov\'{\i}\v{c}ek.
\newblock On purity and applications to coderived and singularity categories.
\newblock {\em Preprint. arXiv:1412.1615v1}, 2014.

\bibitem[Wei94]{weibel}
C.~A. Weibel.
\newblock {\em An introduction to homological algebra}, volume~38 of {\em
  Cambridge Studies in Advanced Mathematics}.
\newblock Cambridge University Press, Cambridge, 1994.

\bibitem[Zhu11]{zhu}
Z.~Zhu.
\newblock On {$n$}-coherent rings, {$n$}-hereditary rings and {$n$}-regular
  rings.
\newblock {\em Bull. Iranian Math. Soc.}, 37(4):251--267, 2011.

\bibitem[ZP19]{zhao-perez}
T.~W. Zhao and M.~A. P{\'e}rez.
\newblock Relative {FP}-injective and {FP}-flat complexes and their model
  structures.
\newblock {\em Commun. Algebra}, 47(4):1708--1730, 2019.

\end{thebibliography}

\end{document}